\documentclass[11pt,letterpaper]{article}
\usepackage{microtype}
\usepackage{amsmath,amssymb,amsfonts,mathtools,amsthm}
\usepackage{booktabs,tabularx,xcolor,graphicx}
\usepackage{flafter,placeins,needspace}
\usepackage{authblk}
\usepackage[round]{natbib}
\usepackage[margin=1in,includefoot,footskip=30pt]{geometry}
\usepackage{hyperref}
\hypersetup{
  colorlinks=true,linkcolor=blue,anchorcolor=blue,citecolor=blue,urlcolor=blue,
  pdftitle={Two Sharp Thresholds in Cyclic Multireference Alignment: Shift Recovery and SDP Tightness},
  pdfauthor={Rui Zheng, Kun Zhang}
}
\allowdisplaybreaks[4]
\ifdefined\pdfglyphtounicode
  \begingroup
  \def\mapdelimiter#1{%
    \pdfglyphtounicode{parenleft#1}{0028}\pdfglyphtounicode{parenright#1}{0029}%
    \pdfglyphtounicode{bracketleft#1}{005B}\pdfglyphtounicode{bracketright#1}{005D}%
    \pdfglyphtounicode{braceleft#1}{007B}\pdfglyphtounicode{braceright#1}{007D}%
    \pdfglyphtounicode{radical#1}{221A}}
  \mapdelimiter{big}\mapdelimiter{Big}\mapdelimiter{bigg}\mapdelimiter{Bigg}
  \def\mapoperator#1{%
    \pdfglyphtounicode{summation#1}{2211}\pdfglyphtounicode{product#1}{220F}%
    \pdfglyphtounicode{integral#1}{222B}\pdfglyphtounicode{union#1}{22C3}%
    \pdfglyphtounicode{circleplus#1}{2A01}}
  \mapoperator{text}\mapoperator{display}
  \endgroup
\fi

\numberwithin{equation}{section}
\newtheorem{theorem}{Theorem}[section]
\newtheorem{lemma}[theorem]{Lemma}
\newtheorem{prop}[theorem]{Proposition}
\newtheorem{cor}[theorem]{Corollary}
\newcommand{\email}[1]{\mbox{\href{mailto:#1}{\nolinkurl{#1}}}}
\newcommand{\R}{\mathbb R}\newcommand{\Z}{\mathbb Z}
\newcommand{\E}{\mathbb E}\newcommand{\PP}{\mathbb P}
\newcommand{\ip}[2]{\langle #1,#2\rangle}
\newcommand{\norm}[1]{\lVert #1\rVert}\newcommand{\one}{\mathbf1}
\newcommand{\Sv}{V_n^{\mathrm{sdp}}}\newcommand{\Dv}{V_n^{\mathrm{disc}}}
\newcommand{\Tv}{V_n^{\mathrm{true}}}
\newcommand{\U}{\mathcal U_n}
\newcommand{\RR}{\mathcal R_n}
\newcommand{\tightprob}{\pi_n}
\newcommand{\phibar}{\overline{\Phi}}
\DeclareMathOperator{\Real}{Re}
\DeclareMathOperator{\Imag}{Im}
\DeclareMathOperator{\conv}{conv}\DeclareMathOperator{\dist}{dist}
\DeclareMathOperator{\ord}{ord}
\DeclareMathOperator{\Span}{span}\DeclareMathOperator{\Var}{Var}
\DeclareMathOperator{\Fix}{Fix}

\newcommand{\tnote}[1]{\par\smallskip\begin{minipage}{\linewidth}\small\raggedright #1\end{minipage}}

\newcommand{\doi}[1]{\href{https://doi.org/#1}{doi: #1}}
\title{Two Sharp Thresholds in Cyclic Multireference Alignment:\\
Shift Recovery and SDP Tightness}
\author[1]{Rui Zheng\footnote{\email{zr2023000789@ruc.edu.cn}}}
\author[2]{Kun Zhang\footnote{Corresponding author. \email{kunzhang@ruc.edu.cn}}}
\affil[1]{Institute of Statistics and Big Data\protect\\Renmin University of China\protect\\Beijing, China}
\affil[2]{School of Information\protect\\Renmin University of China\protect\\Beijing, China}
\date{December 16, 2026}

\begin{document}
\normalsize
\maketitle

\begin{abstract}
For a fixed aperiodic signal of length $L\ge3$ in independent isotropic Gaussian noise, we determine the shift recovery window on the scale $\sigma^2\log n$ and the sharp SDP tightness boundary on the scale $\sigma^2\log\log n$ as $n\to\infty$ and $\sigma\to0$. Between these scales the SDP uniquely solves the discrete problem with high probability although the true shifts are strictly suboptimal. Strictly above the tightness boundary, pairwise independence suffices for a strict gap with high probability. The same constants govern both population gaps. We give a sharp equivalent for the alignment gain and the exact double-logarithmic rate of the relaxation gap. At fixed positive noise the SDP is almost surely eventually inexact, answering the fixed-noise part of Bandeira's Open Problem~10.3 negatively.
\end{abstract}

\section{Introduction}\label{sec:introduction}
In cyclic multireference alignment (MRA), we observe $n$ noisy copies of a signal of length $L$, each shifted by an unknown cyclic offset. To estimate the signal by averaging, we must decide which entries correspond across copies. Only relative shifts are identifiable. If $R_g$ denotes a shift by $g$ positions, fitting a common template to observations $y_i$ aligned by shifts $s_i$ gives
\[
 \min_{u\in\R^L}\sum_i\|R_{s_i}y_i-u\|^2
 =\sum_i\|y_i\|^2-\frac1n\Big\|\sum_i R_{s_i}y_i\Big\|^2 .
\]
Under independent isotropic Gaussian noise, joint maximum likelihood estimation therefore maximizes the squared norm of the aligned sum over $L^{n-1}$ relative configurations. The full semidefinite program (SDP) replaces pairwise shifts by convex combinations of shifts and imposes positive semidefiniteness on the resulting block matrix.

Consider the score at the generating shifts, the best discrete score, and the relaxed optimum,
\[
                         \Tv\le\Dv\le\Sv .
\]
Equality on the left means the true shifts maximize the sample score. Equality on the right means the SDP solves the discrete problem. A single observation can fit better after an incorrect shift, making the true alignment strictly suboptimal. Can the SDP still certify the new optimum, and for how large a range of noise levels?

\citet*{BCSZ} introduced the full relaxation for cyclic MRA and proved stability bounds relative to the true alignment. Their entrywise nonnegativity constraint couples all Fourier frequencies. In the language of non-unique games over compact groups \citep{NUG}, the Fourier coefficients on each edge must come from one probability distribution on shifts. Positive semidefiniteness at each frequency alone does not ensure this.

\citet[Theorems~3.2 and~4.1]{CL} gave a deterministic exactness criterion for finite groups. In MRA with independent isotropic Gaussian noise it certifies the true configuration with high probability for $\sigma\le(1-\eta)\Delta(x)/\sqrt{8\log n}$, where $0<\eta<1$ is fixed and $\Delta(x)$ is the distance to the nearest nontrivial shift of $x$. Their objective sums squared distances over ordered pairs, a constant minus twice our score. One channel satisfies their $o(n\log n)$ condition, and the ratio of largest to smallest orbit separation is bounded for fixed $L$ and fixed aperiodic $x$. Centering preserves the separations and optimizing shifts. For $\sigma\ge(1+\eta)\Delta(x)/\sqrt{8\log n}$ and fixed $\eta>0$, the minimax probability of failing to recover all labels up to a common shift tends to one \citep[Theorem~4.2 and Appendix~A.3]{CL}. Our comparison requires a strict score improvement on the observed sample, which we prove directly.

\citet*[p.~1267]{BKS} asked whether rank recovery in MRA could persist at constant noise even when exact label recovery fails. In the full relative matrix model, a rank-$L$ optimum exists exactly when $\Dv=\Sv$ (Appendix~\ref{app:normalization}). \citet[Open Problem~10.3, p.~139]{Lect} asks when this relaxation is tight with high probability and whether sufficiently many observations guarantee tightness at any fixed noise level.

For angular synchronization, \citet*{BBS} and \citet{ZB} established SDP tightness even when the maximizing phases differ from the true phases. At high noise, \citet{Zhang} bounded the distance from optimal Gram matrices to the lift of a maximum likelihood solution for the SDP and its Burer--Monteiro factorization. Such bounds alone do not determine whether the objective gap is positive. The independent noise in those models enters pairwise measurements. In MRA, pairs sharing an observation share its noise.

We fix an aperiodic signal $x$ of length $L\ge3$ and let $\sigma_n\to0$ as $n\to\infty$. The sharp tightness boundary is $\sigma_n^2\log\log n=A(x)$ to leading order. Each facet of the cone where the identity shift wins has a Gaussian cost, half its squared distance from $x$. The least cost weighted by half the order of the competing shift defines $A(x)$. Strictly below the boundary, mutually independent observations give a unique SDP optimum representing a best discrete alignment with high probability. Strictly above it, pairwise independence suffices for a strict gap with high probability. Recovery has the smaller scale $\sigma_n^2\log n$ with constant $B(x)=\Delta(x)^2/8$. We determine its critical window under independence and exhibit a range where $\Tv<\Dv=\Sv$ with high probability.

The two constants reappear when we normalize by $n^2$ and first let $n\to\infty$ at fixed noise. As $\sigma\downarrow0$, the population gain from optimizing the shifts is asymptotic to an explicit multiple of $\sigma^3e^{-B(x)/\sigma^2}$. A Gaussian crossing calculation yields both this coefficient and the recovery probability. The related problem of template estimation on quotient spaces involves bias of Fr\'echet means \citep{DATP}. Our gain measures an objective difference and need not imply more accurate estimation.

The additional population gain from relaxation is doubly exponentially small with exact double-logarithmic rate $A(x)$. For every fixed $\sigma>0$ it is nevertheless positive, even for periodic signals. Along a pairwise independent sequence the SDP is almost surely inexact for all sufficiently large samples. This answers the fixed-noise question in Open Problem~10.3 in the negative for $L\ge3$. In dimension two every sample is tight.

Sections~\ref{sec:setting}--\ref{sec:population} present the model, thresholds, and population limits. Sections~\ref{sec:recovery-proofs} and~\ref{sec:mechanism} prove the recovery and relaxation results, respectively. Appendices~\ref{app:kernel}--\ref{app:matching} supply the Fourier construction, the spectral bound, and the uniform tightness certificate.

\section{Cyclic Alignment and Orbit Geometry}\label{sec:setting}

\subsection{Relative Shifts and the Semidefinite Relaxation}
For $n\ge1$ observations of length $L\ge2$, let $G=\Z/L\Z$ act by $(R_g y)_a=y_{a-g}$. The true aligning shifts $s^\star\in G^n$ give row $i$ the noiseless component $R_{-s_i^\star}x$. For $s\in G^n$ define
\[
 Q_n(s)=\Big\|\sum_{i=1}^n R_{s_i}y_i\Big\|^2,\qquad
 X^s_{ij}=R_{s_i}^{\mathsf T}R_{s_j}.
\]
The first block row shows that $X^s$ identifies $s$ up to a common shift. The feasible set $\mathcal F_{L,n}$ consists of real symmetric $nL\times nL$ matrices satisfying
\[
 X\succeq0,\qquad X_{ii}=I_L,\qquad
 X_{ij}\in\conv\{R_{-g}:g\in G\}\quad(1\le i,j\le n).
\]
The three values of interest are
\begin{equation}\label{eq:values}
 \Tv=Q_n(s^\star),\qquad \Dv=\max_{s\in G^n}Q_n(s),\qquad
 \Sv=\max_{X\in\mathcal F_{L,n}}\sum_{i,j}\ip{y_i}{X_{ij}y_j}.
\end{equation}
The feasible set is compact and each $X^s$ is feasible with score $Q_n(s)$. Hence
\begin{equation}\label{eq:chain}
                     \Tv\le\Dv\le\Sv .
\end{equation}
For each edge there is a unique probability vector $p_{ij}$ with $X_{ij}=\sum_g p_{ij}(g)R_{-g}$, since $X_{ij}(a,b)=p_{ij}(b-a)$. All Fourier blocks must use this same vector. Appendix~\ref{app:normalization} relates this model to the two label matrix normalizations in the literature.

On $\RR=\{\Tv=\Dv\}$ the true labels attain the discrete optimum. Exact discrete recovery also requires uniqueness of their relative matrix among discrete maximizers. Tightness means $\Dv=\Sv$. Unique tightness, denoted by $\U$, means that some $X^s$ uniquely optimizes the full SDP. Thus $\RR\cap\U$ is precisely unique SDP recovery of the true matrix. Tightness alone guarantees neither uniqueness nor recovery.

\subsection{Centering and the Gaussian Model}\label{sec:gaussian}
Every shift fixes $u=\one/\sqrt L$ and preserves $V=u^\perp$. For $y_i=z_i+c_i u$, $z_i\in V$, restoring the constant components adds $(\sum_i c_i)^2$ to all three scores, independently of the labels or feasible matrix. Applying $R_{s_i^\star}$ to each row and conjugating $X$ by the corresponding block diagonal matrix preserves scores and feasibility. We work with the resulting centered, aligned observations $Y_i$. The true shifts are now zero, all true blocks are identities, and $\Tv=\|\sum_iY_i\|^2$.

In the Gaussian model we write
\begin{equation}\label{eq:model}
 Y_i=x+\sigma Z_i,\quad x\in V,\qquad
 Z_i\sim N(0,I_V),\qquad \mu_\sigma=N(x,\sigma^2 I_V).
\end{equation}
Projection and rotation of isotropic Gaussian noise give this law for fixed generating shifts, or conditionally on shifts independent of the noise. We specify independence within samples separately for each result. No independence across sample sizes is required. All logarithms are natural.

For mutually independent rows with $\sigma>0$, $\RR$ gives exact discrete recovery almost surely. Indeed, two distinct relative matrices differ on some block $(i,j)$ by an operator vanishing on $u$ but nonzero on $V$. Setting the other rows to zero shows their score difference is a nonzero quadratic polynomial on $V^n$. Each of the finitely many tie sets is null under the joint density. Pairwise independence alone does not supply that density.

\subsection{Orbit Geometry and Threshold Constants}\label{sec:orbit-facets}
For the small noise results fix $L\ge3$ and an aperiodic signal $x\in V$, meaning that no nonzero shift fixes $x$. Write
\begin{equation}\label{eq:nearest}
 \Delta_g=\|x-R_gx\|,\quad
 \Delta=\Delta(x)=\min_{g\ne0}\Delta_g,\quad
 m(x)=\#\{g\ne0:\Delta_g=\Delta\},\quad B(x)=\frac{\Delta^2}{8}.
\end{equation}
In particular, $\Delta>0$. Aperiodicity allows some nonconstant Fourier coefficients to vanish. An observation $w$ has maximal projection on $x$ without shifting exactly when it belongs to the cone
\[
 N_g=x-R_{-g}x,\qquad C_x=\{w\in V:\ip{N_h}w\ge0\ \forall h\in G\},
 \qquad F_g=C_x\cap N_g^\perp .
\]
Let $\mathcal G_x$ contain the nonzero shifts $g$ for which the identity can tie with $g$ while all other shifts lose strictly. These are precisely the indices for which $F_g$ is a facet. Indeed, the nonzero normals are pairwise nonparallel, since three distinct points on a sphere cannot be collinear. Thus the remaining tie hyperplanes cannot cover a relatively open ball in $N_g^\perp$. Conversely, strict inequalities persist on a relative ball.

With $\ord(g)=L/\gcd(L,g)$ denoting the order of $g$, define
\begin{equation}\label{eq:facet-cost}
 B_g=\tfrac12\dist(x,F_g)^2,\quad \beta_g=\frac{2}{\ord(g)},\quad
 A(x)=\min_{g\in\mathcal G_x}\frac{B_g}{\beta_g}=\min_{g\in\mathcal G_x}\frac{\ord(g)}4\dist(x,F_g)^2.
\end{equation}
The distance in $B_g$ enforces every cone inequality. A redundant constraint may vanish at an intersection without defining a facet. Appendix~\ref{app:boundary-geometry} treats such intersections separately.

A midpoint calculation relates $A(x)$ to $B(x)$.
\begin{prop}\label{prop:prime-face}
Every nearest shift defines a facet. We have $\min_{g\in\mathcal G_x}B_g=B(x)>0$ and $A(x)\ge B(x)$, with equality in the latter bound precisely when a nearest shift has order two. If $L\ge3$ is prime, then $A(x)=L\Delta^2/16$.
\end{prop}
\begin{proof}
For $g\ne0$, $\ip{N_g}x=\norm{N_g}^2/2$, so the projection of $x$ onto $N_g^\perp$ is $m_g=x-N_g/2=(x+R_{-g}x)/2$. Hence $B_g\ge\norm{N_g}^2/8$, with equality when $m_g\in F_g$. Equal orbit norms give the midpoint margins
\begin{equation}\label{eq:midpoint-margins}
 4\ip{N_h}{m_g}=\norm{N_h}^2+\norm{N_{h-g}}^2-\norm{N_g}^2,\qquad N_0=0 .
\end{equation}
For a nearest shift $g$, the right side is at least $\Delta^2$ whenever $h\notin\{0,g\}$. Thus $g\in\mathcal G_x$ and $B_g=B(x)$. Since $B_g\ge\Delta_g^2/8$ and $\ord(g)\ge2$, equality $B_g/\beta_g=B(x)$ holds exactly when $g$ is a nearest shift of order two. In prime dimension every nonzero shift has order $L$, which gives the formula.
\end{proof}

\subsection{A Four-Dimensional Example}\label{sec:four-orbits}
Consider $x_A=(2,-1,0,-1)$ and $x_B=(\sqrt2,0,-\sqrt2,0)$. Both have $\Delta^2=8$ and $B(x)=1$. For $x_A$ the squared distances at $g=1,2,3$ are $(20,8,20)$. The three margin vectors $(\ip{N_h}{m_g})_{h=1}^3$ from \eqref{eq:midpoint-margins} are $(0,2,2)$, $(8,0,8)$, and $(2,2,0)$. All three midpoints are on facets. The orders $(4,2,4)$ give costs $B_g/\beta_g$ of $(5,1,5)$, so $m(x_A)=1$ and $A(x_A)=1$.

For $x_B$ the squared distances are $(8,16,8)$. The two nearest shifts give margins $(0,4,4)$ and $(4,4,0)$. Here $N_2=N_1+N_3$ and $N_1\perp N_3$, so $F_2$ has codimension two in $V$. Only the two shifts of order four contribute, giving $m(x_B)=2$ and $A(x_B)=2$. Thus equal nearest distances can give different multiplicities and tightness thresholds.

\section{Thresholds for Recovery and Tightness}\label{sec:sample}
Throughout this section we use \eqref{eq:model} with fixed $L\ge3$, fixed aperiodic $x\in V$, $n\to\infty$, and $0<\sigma=\sigma_n\to0$. The two noise scales are
\begin{equation}\label{eq:scales}
 \sigma_{\mathrm{rec}}(n)=\frac{\Delta}{\sqrt{8\log n}},
 \qquad \sigma_{\mathrm{sdp}}(n)=\sqrt{\frac{A(x)}{\log\log n}} .
\end{equation}
Their ratio $\sigma_{\mathrm{sdp}}(n)/\sigma_{\mathrm{rec}}(n)
=\sqrt{A(x)\log n/(B(x)\log\log n)}$ tends to infinity.

\subsection{Exact Recovery and Its Critical Window}\label{sec:true-recovery}
If $x$ were known, a competing shift would win on a given row with probability
\begin{equation}\label{eq:crossing}
 p_\sigma=\PP\!\left\{\max_{g\ne0}\ip{x}{(R_g-I)Y}>0\right\},
 \qquad Y\sim\mu_\sigma .
\end{equation}
Even when the template is fitted to the same sample, $p_\sigma$ determines the recovery probability.

\begin{theorem}\label{th:recovery}
Suppose the rows are mutually independent within each sample. Then
\begin{align}
 p_\sigma&\sim\frac{2m(x)}{\Delta\sqrt{2\pi}}\,
                 \sigma e^{-B(x)/\sigma^2},\label{eq:crossing-asymp}\\
 \PP(\RR)&=e^{-np_\sigma}+o(1).\label{eq:recovery-prob}
\end{align}
The error in \eqref{eq:recovery-prob} is absolute. In particular, $\PP(\RR)\to1$ if $\limsup_n\sigma_n^2\log n<B(x)$, and $\PP(\RR)\to0$ if $\liminf_n\sigma_n^2\log n>B(x)$. For each fixed $c\in\R$,
\begin{equation}\label{eq:rec-window}
 \frac{B(x)}{\sigma_n^2}=\log n-\tfrac12\log\log n+c+o(1)
 \quad\Longrightarrow\quad
 \PP(\RR)\longrightarrow\exp\!\left\{-\frac{m(x)e^{-c}}{2\sqrt\pi}\right\}.
\end{equation}
\end{theorem}

The leading threshold agrees with \citet{CL}. The window also detects the multiplicity $m(x)$. Section~\ref{sec:sample-sandwich} proves this by controlling all optimal aligned means.

Above the threshold a single change suffices under weaker independence.
\begin{prop}\label{prop:true-label-failure}
Suppose the rows in \eqref{eq:model} are pairwise independent. For every $c>B(x)$ there exist $r_*,h,K,M>0$ such that, for $0<\sigma<r_*$ and $n\ge e^{c/\sigma^2}$, with probability at least $1-Ke^{-h/\sigma^2}-M\sigma$ there exists a change of a single true label that strictly increases the score.
\end{prop}
Section~\ref{sec:strict-change} exhibits a region where this change improves the score for every sample mean near $x$.

\subsection{The Tightness Boundary and Separation of Scales}
Recall that $\U$ requires uniqueness of the full relative matrix.

\begin{theorem}\label{th:sharp-boundary}
Fix $L\ge3$ and aperiodic $x\in V$ in \eqref{eq:model}, and take $\sigma_n\to0$ as $n\to\infty$. The first implication assumes mutual independence within each sample. The second requires only pairwise independence.
\begin{align}
 \limsup_{n\to\infty}\sigma_n^2\log\log n<A(x)
   &\quad\Longrightarrow\quad \PP(\U)\longrightarrow1,\label{eq:subcritical-tightness}\\
 \liminf_{n\to\infty}\sigma_n^2\log\log n>A(x)
   &\quad\Longrightarrow\quad \PP\{\Sv>\Dv\}\longrightarrow1.\label{eq:supercritical-gap}
\end{align}
Both statements allow missing nonconstant Fourier modes and arbitrary dependence across sample sizes.
\end{theorem}

The exponent $2/\ord(g)$ measures the gain from correlating observations at different distances from a facet. Section~\ref{sec:mechanism} proves \eqref{eq:supercritical-gap} quantitatively. Appendix~\ref{app:matching} proves \eqref{eq:subcritical-tightness} uniformly over feasible matrices.

\begin{cor}\label{cor:recovery-separation}
Under mutual independence within each sample, suppose
\begin{equation}\label{eq:recovery-separation}
 \liminf_{n\to\infty}\sigma_n^2\log n>B(x),\qquad
 \limsup_{n\to\infty}\sigma_n^2\log\log n<A(x).
\end{equation}
With probability tending to one, $\Tv<\Dv=\Sv$ and a best discrete relative matrix is the unique SDP optimum. More generally, throughout the setting of Theorem~\ref{th:recovery},
\begin{equation}\label{eq:true-unique}
 \PP(\RR\cap\U)=\PP(\RR)+o(1).
\end{equation}
\end{cor}
\begin{proof}
Choose $c$ strictly between $B(x)$ and the first lower limit in \eqref{eq:recovery-separation}. Intersect the improvement event of Proposition~\ref{prop:true-label-failure} with $\U$ from \eqref{eq:subcritical-tightness}. Both have probability tending to one.

For \eqref{eq:true-unique}, take any subsequence along which $np_\sigma$ has a limit in $[0,\infty]$. If it diverges, $\PP(\RR)\to0$ by \eqref{eq:recovery-prob}. Otherwise \eqref{eq:crossing-asymp} gives $\log n\le B(x)/\sigma^2-\log\sigma+O(1)$, so $\sigma^2\log\log n\to0$ and $\PP(\U)\to1$ by \eqref{eq:subcritical-tightness} (extend the subsequence with $\sigma_n=1/n$ and independent rows at unused sizes). In either case $\PP(\RR\setminus\U)\to0$. Every subsequence has a further subsequence of this form.
\end{proof}

The middle row of Table~\ref{tab:regimes} separates the two events. The SDP certifies a unique relative alignment that strictly outscores the true one. In the recovery window, $\PP(\U)\to1$ while the probability of certifying the true matrix has the nondegenerate limit in \eqref{eq:rec-window}, by \eqref{eq:true-unique}.

\begin{table}[!htb]
\centering
\caption{Recovery and tightness across noise regimes.}\label{tab:regimes}
\smallskip
\begin{tabular*}{\linewidth}{@{\extracolsep{\fill}\hspace{0.8em}}lccc@{\hspace{0.8em}}}
\toprule
Noise regime & Optimal values & Exact recovery & SDP tightness\\
\midrule
Low          & $\Tv=\Dv=\Sv$ & Yes & Tight\\
Intermediate & $\Tv<\Dv=\Sv$ & No  & Tight\\
Higher       & $\Tv<\Dv<\Sv$ & No  & Not tight\\
\bottomrule
\end{tabular*}
\tnote{All entries hold with high probability under \eqref{eq:model} for fixed $L\ge3$, fixed aperiodic $x$, mutually independent rows, $n\to\infty$ and $\sigma_n\to0$. Put $r_n=\sigma_n^2\log n$ and $t_n=\sigma_n^2\log\log n$. Low noise requires $\limsup r_n<B(x)$, intermediate noise requires $\liminf r_n>B(x)$ and $\limsup t_n<A(x)$, and higher noise requires $\liminf t_n>A(x)$. Recovery is up to a common shift. In both tight regimes the SDP optimizer is unique.}
\end{table}
\FloatBarrier

\section{Population Gaps and Their Decay Rates}\label{sec:population}
At a fixed observation law, normalization by $n^2$ gives a population limit for each term of \eqref{eq:chain}.

\subsection{Variational Representations and Empirical Limits}
For $\nu=\sum_i w_i\delta_{y_i}$ of finite support, let $D(\nu)$ and $S(\nu)$ be the square roots of the discrete and relaxed optima for rows $w_i y_i$ in \eqref{eq:values}. Write $W_1$ for the infimum of $\E\|Y-Y'\|$ over couplings of two laws.

\begin{theorem}\label{th:population-representation}
Let $\mu$ be a probability measure on $\R^L$ with finite first moment. Both functionals admit unique continuous extensions in $W_1$, given by
\begin{align}
 D(\mu)&=\max_{\norm{v}\le1}\int\max_{g\in G}\ip{v}{R_gy}\,d\mu(y),\label{eq:droot}\\
 S(\mu)&=\sup_{(U_j),\,\norm b\le1}\int\max_j\ip{b}{U_j y}\,d\mu(y).\label{eq:sroot}
\end{align}
In the latter expression the supremum runs over all nonempty finite families of linear isometries from $\R^L$ into a common real Hilbert space, subject to $U_i^*U_j\in\conv\{R_{-g}:g\in G\}$. Both functionals are $1$-Lipschitz and satisfy $0\le D(\mu)\le S(\mu)\le m_1(\mu):=\int\norm y\,d\mu(y)$.
\end{theorem}
\begin{proof}
For a feasible matrix, $U_i=X^{1/2}J_i$, with $J_i$ the embedding into coordinate block $i$, gives $U_i^*U_j=X_{ij}$ and $U_i^*U_i=I_L$. Conversely any admissible family gives a feasible Gram matrix with weighted root value $\|\sum_iw_iU_i y_i\|$. Given $(U_k),b$ in \eqref{eq:sroot}, choose a maximizing index $k_i$ for each row. The Gram matrix of the $U_{k_i}$ is feasible, so the integral is at most the finite-support optimum. For the reverse inequality, use a feasible Gram family and take $b$ along its weighted sum (zero if the sum vanishes). Each rowwise maximum dominates the score at its original index. The family of cyclic shifts gives \eqref{eq:droot} by the same argument, with attainment by compactness and continuity.

Every integrand $f$ is $1$-Lipschitz and vanishes at zero, so $|f(y)|\le\norm y$. The shifts form an admissible family in \eqref{eq:sroot}. For every coupling, $|\E f(Y)-\E f(Z)|\le\E\norm{Y-Z}$, which proves the stated $W_1$ bounds. Moving the tail to zero and the remaining mass to a finite net approximates any law of finite first moment in $W_1$, so the extensions are unique. Splitting an atom leaves every integral unchanged.
\end{proof}

The population relaxation gap is $\Gamma(\mu)=S(\mu)^2-D(\mu)^2$.
\begin{theorem}\label{th:empirical-limits}
Let $(Y_i)_{i\ge1}$ be a sequence of pairwise independent observations with common law $\mu$ and $\E\norm Y<\infty$. Evaluate the scores on the first $n$ rows with the identity as the true alignment. Almost surely,
\begin{equation}\label{eq:empirical-limits}
 \frac{\Tv}{n^2}\longrightarrow\|\E Y\|^2,\qquad
 \frac{\Dv}{n^2}\longrightarrow D(\mu)^2,\qquad
 \frac{\Sv}{n^2}\longrightarrow S(\mu)^2.
\end{equation}
The three normalized roots also converge in $L^1$. If $\E\norm Y^2<\infty$, the normalized scores in \eqref{eq:empirical-limits} and their pairwise differences converge in $L^1$.
\end{theorem}
\begin{proof}
For the empirical law $\widehat\mu_n=n^{-1}\sum_i\delta_{Y_i}$, the last two normalized roots are $D(\widehat\mu_n)$ and $S(\widehat\mu_n)$ by Theorem~\ref{th:population-representation}. The first is the supremum of $\int\ip{v}{y}\,d\widehat\mu_n(y)$ over $\|v\|\le1$. Every integrand in these three representations is $1$-Lipschitz. Fix a finite quantizer $Q$ with grid diameter $B_0$, error $e=\E\norm{Y-QY}$, cell probabilities $p_j$ and empirical frequencies $\widehat p_j$. The oscillation of each integrand on the grid is at most $B_0$. Simultaneously for all such $f$,
\[
 |(\widehat\mu_n-\mu)f|\le n^{-1}\sum_i\norm{Y_i-QY_i}
       +\tfrac{B_0}2\sum_j|\widehat p_j-p_j|+ e .
\]
For a fixed grid, the residuals and each sequence of cell indicators are integrable, identically distributed and pairwise independent across rows. Applying the strong law of \citet[Theorem~1]{Etemadi} to these scalar sequences bounds the upper limit on the right by $2e$. A countable sequence of grids with $e\downarrow0$ gives all three almost sure limits. On a $k$-point grid, $\Var(\widehat p_j)=p_j(1-p_j)/n$ and Cauchy--Schwarz give $\E\sum_j|\widehat p_j-p_j|\le\sqrt{(k-1)/n}$. Taking limits in the same order proves $L^1$ convergence of the roots.

With a finite second moment, each squared empirical root is bounded by $n^{-1}\sum_i\|Y_i\|^2$. Truncating each summand at $M$ leaves a bounded average and a remainder of expectation at most $\E[\|Y\|^2\one_{\{\|Y\|^2>M\}}]\to0$ uniformly in $n$. This gives uniform integrability and the asserted $L^1$ limits.
\end{proof}

\subsection{Small-Noise Asymptotics}\label{sec:rates}
For \eqref{eq:model}, the population counterpart of \eqref{eq:chain} is
\begin{equation}\label{eq:pop-chain}
             \|x\|^2\le D(\mu_\sigma)^2\le S(\mu_\sigma)^2 .
\end{equation}
We write the two differences as
\begin{equation}\label{eq:gaps}
 G_\sigma=D(\mu_\sigma)^2-\|x\|^2,\qquad
 \Gamma_\sigma=S(\mu_\sigma)^2-D(\mu_\sigma)^2.
\end{equation}
These quantities depend only on the marginal law. We take $\sigma\downarrow0$ after the fixed-law limit in \eqref{eq:empirical-limits}.

Writing $z=rv$ with $\|v\|=1$ and minimizing over $r\ge0$ and $v$ gives the Fr\'echet variance on the orbit space \citep{DATP},
\[
 \min_{z\in V}\E\min_{g\in G}\|R_gY-z\|^2=\E\|Y\|^2-D(\mu_\sigma)^2.
\]
Thus $G_\sigma$ measures the reduction in expected squared loss relative to the true alignment with template $x$, distinct from the estimation error of a fitted template.

Fix $L\ge3$ and an aperiodic $x\in V$ in the next two theorems. The first gain is determined to leading order by the crossing probability \eqref{eq:crossing}.
\begin{theorem}\label{th:discrete-gain}
As $\sigma\downarrow0$,
\begin{equation}\label{eq:gain-asymp}
 G_\sigma\sim 4\sigma^2p_\sigma
       \sim \frac{8m(x)}{\Delta\sqrt{2\pi}}\,\sigma^3 e^{-B(x)/\sigma^2},
 \qquad \sigma^2\log\frac{\|x\|^2}{G_\sigma}\longrightarrow B(x).
\end{equation}
For mutually independent rows in each sample, $n\to\infty$ and $\sigma=\sigma_n\to0$,
\begin{equation}\label{eq:recovery-gain}
 \PP\{\Tv=\Dv\}
     =e^{-np_\sigma}+o(1)
     =\exp\!\left(-\frac{nG_\sigma}{4\sigma^2}\right)+o(1)
\end{equation}
with absolute errors.
\end{theorem}

Conditional on a crossing, the mean excess projection on $x$ is asymptotic to $2\sigma^2$. Squaring the root value contributes the other factor of two in \eqref{eq:gain-asymp}. Section~\ref{sec:direction} shows that optimizing the direction preserves this leading term.

For the second gap we identify the rate after taking two logarithms.
\begin{theorem}\label{th:population-rate}
For $\mu_\sigma=N(x,\sigma^2I_V)$,
\begin{equation}\label{eq:population-rate}
       \lim_{\sigma\downarrow0}\sigma^2\log\log\frac{\norm{x}^2}{\Gamma_\sigma}=A(x).
\end{equation}
In particular,
\begin{equation}\label{eq:negligible}
 \frac{\Gamma_\sigma}{G_\sigma}\longrightarrow0,\qquad
 S(\mu_\sigma)^2-\|x\|^2\sim G_\sigma
      \sim\frac{8m(x)}{\Delta\sqrt{2\pi}}\,\sigma^3 e^{-B(x)/\sigma^2}.
\end{equation}
\end{theorem}

Table~\ref{tab:thresholds} pairs the two thresholds with their population counterparts. The same Gaussian tail determines both the frequency of crossings and the gain they yield. For $\Gamma_\sigma$, a feasible perturbation gives a lower bound and tightness at selected sample sizes gives an upper bound (Section~\ref{sec:inversion}). These determine the double-logarithmic rate, leaving the prefactor open.

\begin{table}[!htb]
\centering
\caption{Sample thresholds and population gaps for fixed aperiodic $x$ and $L\ge3$.}\label{tab:thresholds}
\smallskip
\begin{tabular*}{\linewidth}{@{\extracolsep{\fill}\hspace{1.1em}}lcc@{\hspace{1.1em}}}
\toprule
Problem & Sample threshold & Population gap as $\sigma\downarrow0$\\
\midrule
\addlinespace[3pt]
Shift recovery & $\sigma_n^2\log n=B(x)$
 & $\displaystyle G_\sigma\sim\frac{8m(x)}{\Delta\sqrt{2\pi}}\,\sigma^3 e^{-B(x)/\sigma^2}$\\
\addlinespace[7pt]
SDP tightness & $\sigma_n^2\log\log n=A(x)$
 & $\displaystyle \sigma^2\log\log\frac{\|x\|^2}{\Gamma_\sigma}\longrightarrow A(x)$\\
\addlinespace[3pt]
\bottomrule
\end{tabular*}
\tnote{The middle column gives leading scales for independent rows and $\sigma_n\to0$. Table~\ref{tab:regimes} specifies the strict regimes and \eqref{eq:rec-window} gives the recovery window. The population column depends only on the law of one observation.}
\end{table}
\FloatBarrier

In Section~\ref{sec:four-orbits}, both signals have $B(x)=1$. Their multiplicities give coefficients $2/\sqrt\pi$ and $4/\sqrt\pi$ of $\sigma^3e^{-1/\sigma^2}$ in $G_\sigma$. The different shift orders give rates $A(x_A)=1$ and $A(x_B)=2$ for $\Gamma_\sigma$.

\Needspace{6\baselineskip}
\subsection{Fixed Noise and the Dimension Boundary}\label{sec:fixed-noise}
At fixed noise, strictness extends to periodic signals and to non-Gaussian laws.
\begin{theorem}\label{th:positive-density}
Let $L\ge3$. If a law $\mu$ on $V$ has finite first moment and an everywhere positive continuous density with respect to Lebesgue measure on $V$, then $\Gamma(\mu)>0$. Along any sequence as in Theorem~\ref{th:empirical-limits},
\begin{equation}\label{eq:fixed-limit}
 \frac{\Sv-\Dv}{n^2}\longrightarrow\Gamma(\mu)>0\quad\text{almost surely}.
\end{equation}
In particular, almost surely $\Sv-\Dv>\tfrac12\Gamma(\mu)n^2$ for every sufficiently large $n$. This applies to $\mu_\sigma$ for every fixed $x\in V$ and every fixed $\sigma>0$, including signals with a nontrivial stabilizer.
\end{theorem}

Thus for fixed positive Gaussian noise and $L\ge3$ the tightness probability tends to zero, answering the fixed-noise question of \citet[Open Problem~10.3]{Lect} in the negative. The small size of $\Gamma_\sigma$ in Theorem~\ref{th:population-rate} explains why this limit need not be apparent at moderate sample sizes.

The centered space in dimension two has only one direction up to sign.
\begin{prop}\label{prop:two}
If $L=2$ and the data lie in $V$, then every sample satisfies
\[
 \sqrt{\Sv}=\sqrt{\Dv}=\sum_i\norm{y_i}.
\]
Tightness for arbitrary rows in $\R^2$ follows by the constant-coordinate reduction in Section~\ref{sec:setting}. For every law on $V$ with finite first moment, $S(\mu)=D(\mu)=\E\norm Y$.
\end{prop}
\begin{proof}
On $V=\Span\{(1,-1)\}$ the nonidentity shift changes sign, so all rows can be aligned with the same unit direction. Their sum then attains the triangle bound $\sum_i\norm{y_i}$, which also bounds every Gram sum by isometry. In that direction \eqref{eq:droot} gives $\E\norm Y$, the upper bound on $S(\mu)$ in Theorem~\ref{th:population-representation}.
\end{proof}

\section{Shift Recovery and the Population Alignment Gain}\label{sec:recovery-proofs}

\subsection{Gaussian Crossings of Orbit Bisectors}\label{sec:crossings}
Let $a=\|x\|$ and $v_0=x/a$. For $Y=x+\sigma Z$ under \eqref{eq:model}, the excess projection on $x$ for $g\ne0$ is
\begin{equation}\label{eq:excess-proj}
 X_g=\ip{x}{(R_g-I)Y}=-\ip{N_g}{Y}
     =\sigma\Delta_g(\zeta_g-t_g),\qquad
 \zeta_g=-\ip{N_g/\Delta_g}{Z},\quad t_g=\frac{\Delta_g}{2\sigma}.
\end{equation}
Here $\ip{N_g}x=\Delta_g^2/2$ and $\zeta_g$ is standard normal since $N_g\in V$. For $r_+=\max(r,0)$ set $X_*=\max_{g\ne0}(X_g)_+$. We seek $p_\sigma=\PP(X_*>0)$ and $\E X_*$.

Write $\phi$ and $\phibar$ for the standard normal density and upper tail, and $\psi(t)=\E(\zeta_g-t)_+$. Substitution of $z=t+u/t$ gives, for $t>0$,
\begin{align}
 \phibar(t)&=\frac{\phi(t)}{t}\int_0^\infty e^{-u-u^2/(2t^2)}\,du,\label{eq:gauss-tail}\\
 \psi(t)&=\phi(t)-t\phibar(t)
 =\frac{\phi(t)}{t^2}\int_0^\infty u e^{-u-u^2/(2t^2)}\,du.\label{eq:gauss-positive}
\end{align}
By $0\le1-e^{-s}\le s$ for $s\ge0$, both integrals equal $1+O(t^{-2})$. Uniformly over nonzero shifts,
\begin{equation}\label{eq:single-excess}
 \E(X_g)_+=\sigma\Delta_g\psi(t_g)
 =\frac{4\sigma^3}{\Delta_g\sqrt{2\pi}}\,
     e^{-\Delta_g^2/(8\sigma^2)}(1+O(\sigma^2)).
\end{equation}

Shifts farther than $\Delta$ have strictly higher exponential cost. Distinct nearest shifts satisfy $\E\zeta_g\zeta_h=1-\Delta_{g-h}^2/(2\Delta^2)\le1/2$, so $(\zeta_g+\zeta_h)/2$ has standard deviation $s\le\sqrt3/2$. A simultaneous crossing requires this average to exceed $t=\Delta/(2\sigma)$. Also
$\min((X_g)_+,(X_h)_+)\le((X_g+X_h)/2)_+$.
For $s>0$, the resulting bounds are $\phibar(t/s)$ for the probability and $\sigma\Delta s\psi(t/s)$ for the expected minimum. These are $O(\sigma e^{-\Delta^2/(6\sigma^2)})$ and $O(\sigma^3 e^{-\Delta^2/(6\sigma^2)})$, respectively, and both vanish for $s=0$. For any nonnegative list the sum minus the maximum is bounded by the sum of the pairwise minima. Apply this to the crossing indicators and to the positive parts. Since $\Delta^2/6>B(x)$, we obtain \eqref{eq:crossing-asymp} and
\begin{equation}\label{eq:max-excess}
 \E X_*\sim\sum_{g\ne0}\E(X_g)_+
 \sim\frac{4m(x)}{\Delta\sqrt{2\pi}}\sigma^3e^{-B(x)/\sigma^2}
 \sim 2\sigma^2p_\sigma .
\end{equation}
This counts each shift once, including a shift of order two. No independence of the projections has been used.

\subsection{Localization of the Optimal Direction}\label{sec:direction}
For unit $v\in V$ put $h_v(y)=\max_g\ip v{R_gy}$. A folding $W_v(y)$ is any maximizing shift of $y$, selected measurably by a fixed ordering. We first treat any law on $V$ with a finite first moment.

\begin{lemma}\label{lem:optimal-folding}
Fix a unit vector $v$ attaining \eqref{eq:droot}. Every measurable folding $W=W_v(Y)$ in direction $v$ satisfies $\E W=D(\mu)v$. Any two such measurable foldings agree almost surely. In particular, if $R_gv=v$, then $R_gY=Y$ almost surely.
\end{lemma}
\begin{proof}
For every unit $b$, $\ip b{\E W}\le\E\max_g\ip b{R_gY}\le D(\mu)$, with equality at $b=v$, so $\E W=D(\mu)v$. Given two foldings, take the one with the larger value in a fixed coordinate, pointwise. This too is optimal, and its coordinate dominates both original coordinates with the same mean. They agree almost surely. Repeating over coordinates proves uniqueness. If $R_gv=v$, then $R_gW$ is another optimal folding. Commutativity gives $R_gY=Y$ almost surely.
\end{proof}

Under \eqref{eq:model} let $H_\sigma(v)=\E h_v(Y)$ and $M_\sigma(v)=\E W_v(Y)$. Since $Y\in V$ and $H_\sigma(v_0)\ge a>0$, projecting onto $V$ and using positive homogeneity reduces \eqref{eq:droot} to a maximum over the unit sphere in $V$. The next local estimate will also control fluctuations at the empirical maximizer.

\begin{lemma}\label{lem:pop-direction}
For sufficiently small $\sigma>0$, the maximizers of $H_\sigma$ form one shift orbit. In a fixed spherical neighborhood $U$ of $v_0$ its representative $v_\sigma$ satisfies
\begin{equation}\label{eq:pop-local}
 \|v_\sigma-v_0\|\le Ce^{-c/\sigma^2},\qquad
 H_\sigma(v_\sigma)-H_\sigma(v)\ge c\|v-v_\sigma\|^2\quad(v\in U)
\end{equation}
for positive constants depending only on $x,L$.
\end{lemma}
\begin{proof}
Uniformly in $v$, $|H_\sigma(v)-h_v(x)|\le\sigma\E\|Z\|$. The noiseless maximizers are the shifts of $v_0$. Take a sufficiently small spherical ball $U$ around $v_0$ with disjoint translates. By compactness, every maximizing orbit meets $U$ for small $\sigma$. Fix $\eta>0$ such that the identity wins uniquely for $v\in U$ and $\|y-x\|<\eta$. Then $M_\sigma(v)=x+O(e^{-c/\sigma^2})$ uniformly there, by Cauchy--Schwarz and the exponential moment of $\|Z\|^2/4$. Lemma~\ref{lem:optimal-folding} gives $D(\mu_\sigma)v_\sigma=M_\sigma(v_\sigma)$ at any maximizer in $U$, proving the first bound by normalization.

To bound the Lipschitz constant of $M_\sigma$, suppose $u,v\in U$ select distinct shifts $i,j$ at $y$. Then $\|y-x\|\ge\eta$ and $0\le\ip{(R_{-i}-R_{-j})u}{y}\le2\|u-v\|\|y\|$. The normal has length bounded below by a positive constant by aperiodicity. In orthonormal coordinates $y=(z,w)$ with $z$ along this normal, shrinking $U$ gives $|z|\le C\|u-v\|\|w\|$ and $\|y\|\le2\|w\|$. Outside the ball the density of $Y$ is bounded by $2^{(L-1)/2}e^{-\eta^2/(4\sigma^2)}$ times the density of $N(x,2\sigma^2 I_V)$. Under the latter law $z,w$ are independent, the density of $z$ is at most $C/\sigma$, and $\E\|w\|^2$ is bounded. Integrating $2\|y\|$ over the indicated band, first in $z$, and summing over the finitely many pairs bounds the Lipschitz constant by $C\sigma^{-1}e^{-\eta^2/(4\sigma^2)}$.

Finally, $H_\sigma(v_\sigma)\ge\ip{v_\sigma}{M_\sigma(v)}$. Hence
\[
 H_\sigma(v)-H_\sigma(v_\sigma)
 \le\ip{v-v_\sigma}{M_\sigma(v)}
 \le\left(-\tfrac12 D(\mu_\sigma)+o(1)\right)\|v-v_\sigma\|^2 ,
\]
using $\ip{v-v_\sigma}{v_\sigma}=-\|v-v_\sigma\|^2/2$. As $D(\mu_\sigma)\ge a$, this proves the quadratic loss and uniqueness in $U$.
\end{proof}

\begin{proof}[Proof of the population assertion of Theorem~\ref{th:discrete-gain}]
At $v_0$ the gain in the root is $H_\sigma(v_0)-a=\E X_*/a$. To bound the optimized root, put
\[
 s_g(v)=\|(R_{-g}-I)v\|,\qquad
 b_g(v)=\frac{\ip{v}{(I-R_g)x}}{s_g(v)}\quad(g\ne0).
\]
For $v$ near $v_0$, the positive part of $\ip{v}{(R_g-I)Y}$ has expectation $\sigma s_g(v)\psi(b_g(v)/\sigma)$. At $v_0$, $s_g(v_0)=\Delta_g/a$ and $b_g(v_0)=\Delta_g/2$. Both functions are Lipschitz and bounded away from zero on a sufficiently small $U$. By \eqref{eq:pop-local},
\[
 \max_{g\ne0}\frac{|b_g(v_\sigma)^2-b_g(v_0)^2|}{\sigma^2}
      \le C\sigma^{-2}e^{-c/\sigma^2}\longrightarrow0 .
\]
The Gaussian exponential and the prefactor $s_g(v)/b_g(v)^2$ thus change by factors $1+o(1)$, uniformly in $g$. By \eqref{eq:gauss-positive} and $\ip{v_\sigma}x\le a$,
\[
 \frac{\E X_*}{a}
 \le D(\mu_\sigma)-a
 \le\sum_{g\ne0}\sigma s_g(v_\sigma)\psi(b_g(v_\sigma)/\sigma)
 \sim\frac1a\sum_{g\ne0}\E(X_g)_+
 \sim\frac{\E X_*}{a}.
\]
Multiplication by $D(\mu_\sigma)+a\to2a$ gives $G_\sigma\sim2\E X_*$. Equation~\eqref{eq:max-excess} proves the equivalent, and $\sigma^2\log\sigma\to0$ gives the logarithmic limit.
\end{proof}

\subsection{Strict Suboptimality of the True Alignment}\label{sec:strict-change}
A fixed ball of observations suffices for strict improvement above the recovery threshold.

\begin{proof}[Proof of Proposition~\ref{prop:true-label-failure}]
Choose a shift $T$ with $\norm{x-Tx}=\Delta$ and $\Delta/2<R<\sqrt{2c}$. For $b_0>1/2$ close enough to $1/2$, $e=b_0(T^{-1}x-x)$ satisfies $\|e\|<R$ and $\ip{x}{(T-I)(x+e)}=(b_0-1/2)\Delta^2>0$. By continuity, choose $r_*,s>0$ with $\norm e+r_*<R$ so that $\ip v{(T-I)(x+u)}>0$ for all $v\in B(x,s)$ and $u\in B(e,r_*)$. Write $\bar Y=n^{-1}\sum_{j=1}^n Y_j$ for the sample mean. If $\bar Y\in B(x,s)$ and $\sigma Z_i\in B(e,r_*)$, changing only row $i$ increases the discrete score by
\[
 2n\ip{\bar Y}{(T-I)Y_i}+\norm{(T-I)Y_i}^2>0 .
\]

For $0<\sigma<r_*$, a hit $Z_i\in B(e/\sigma,1)$ puts $\sigma Z_i$ in the required ball. On this unit ball the Gaussian density is at least $(2\pi)^{-\dim(V)/2}\exp[-R^2/(2\sigma^2)]$. Thus its probability $p$ is at least $k\exp[-R^2/(2\sigma^2)]$ for a fixed $k>0$.

The number of hits has mean $np$ and variance at most $np$ by pairwise independence. Chebyshev's inequality bounds the chance of no hit by $1/(np)$. Also $\PP\{\norm{\bar Y-x}\ge s\}\le\sigma\E\norm{Z_1}/s$. A union bound gives the assertion with $h=c-R^2/2>0$.
\end{proof}

\subsection{The Probability of Exact Recovery}\label{sec:sample-sandwich}
Near the threshold, winning margins can be arbitrarily small. We sandwich $\RR$ between events defined row by row while allowing the fitted direction to depend on the whole sample.

\begin{proof}[Proof of Theorem~\ref{th:recovery} and \eqref{eq:recovery-gain}]
Section~\ref{sec:crossings} gives \eqref{eq:crossing-asymp}. Write $\bar Y=n^{-1}\sum_iY_i$, $b_s=n^{-1}\sum_iR_{s_i}Y_i$ and $H_n(v)=n^{-1}\sum_i h_v(Y_i)$. Interchanging maxima gives $\max_{\|v\|=1}H_n(v)=\max_s\|b_s\|$. For each maximizing $s$, $\|b_s\|\ge\|\bar Y\|>0$ almost surely. Hence $b_s/\|b_s\|$ maximizes $H_n$ and each chosen shift maximizes its row's projection on $b_s$. Choose the common shift closest in direction to $v_0$. Since $\sup_{\|v\|=1}|H_n(v)-h_v(x)|\le\sigma n^{-1}\sum_i\|Z_i\|=o_p(1)$ by Markov's inequality, compactness and the noiseless maximizers place all representative directions in $U$ with probability tending to one. Use $\eta$ from Lemma~\ref{lem:pop-direction}. On this event each representative keeps every row in $B(x,\eta)$ unchanged, so
\begin{equation}\label{eq:mean-control}
 \max_s\|b_s-x\|
 \le\|\bar Y-x\|+\frac2n\sum_i\|Y_i\|\one_{\{\|Y_i-x\|\ge\eta\}},
\end{equation}
where the maximum is restricted to these optimal representatives.

If $n<\sigma^{-6}$, then $\PP\{\max_i\|Y_i-x\|\ge\eta\}\le n\,2^{(L-1)/2}e^{-\eta^2/(4\sigma^2)}=o(1)$ by the Gaussian exponential moment. Thus $\PP(\RR)\to1$ and $np_\sigma\to0$. Now take $n\ge\sigma^{-6}$. The first term in \eqref{eq:mean-control} has second moment $(L-1)\sigma^2/n=O(\sigma^8)$. The second has expectation $O(e^{-c_1/\sigma^2})$ for some $c_1>0$. Hence $\bar Y$ and all optimal representative means lie within $\sigma^3$ of $x$ with probability tending to one.

Choose $R>\|x\|$ with $(R-\|x\|)^2/4>B(x)$. Put $M_i=\max_{g\ne0}\ip{x}{(R_g-I)Y_i}$ and define
\[
 E_i^-=\{\|Y_i\|\le R,\ M_i>2R\sigma^3\},\qquad
 E_i^+=\{\|Y_i\|>R\}\cup\{M_i\ge-2R\sigma^3\}.
\]
Writing $p^\pm=\PP(E_i^\pm)$, we have $p^-\le p_\sigma\le p^+$. The Gaussian tail bound gives $\PP(\|Y\|>R)=o(p_\sigma)$. By \eqref{eq:excess-proj}, the density of $X_g$ on $[-2R\sigma^3,2R\sigma^3]$ is at most $C\sigma^{-1}\exp(-B(x)/\sigma^2+R\sigma)$. It follows that
\begin{equation}\label{eq:band-error}
 p^+-p^-\le\PP(\|Y\|>R)+\sum_{g\ne0}\PP(|X_g|\le2R\sigma^3)
      =o(p_\sigma).
\end{equation}

On the localization event, if some $E_i^-$ occurs, the corresponding shift improves the projection on $\bar Y$, hence strictly increases the true score by the expansion in Section~\ref{sec:strict-change}. If no $E_i^+$ occurs, the identity wins strictly in every row at every optimal representative mean, since
$|\ip{b_s-x}{(R_g-I)Y_i}|\le2R\sigma^3$.
Thus the true labels are optimal. Independence across rows gives
\[
 (1-p^+)^n-o(1)\le\PP(\RR)\le(1-p^-)^n+o(1).
\]
Along any subsequence with $np_\sigma\to\lambda\in[0,\infty]$, both bounds tend to $e^{-\lambda}$ by \eqref{eq:band-error}, with $e^{-\infty}=0$. For finite $\lambda$ this follows from $n(p^\pm)^2\to0$, and for infinite $\lambda$ from $(1-p^-)^n\le e^{-np^-}$. Equation~\eqref{eq:gain-asymp} gives the same limit for $\exp(-nG_\sigma/(4\sigma^2))$. Together with the case $n<\sigma^{-6}$, the subsequence argument proves both absolute error statements.

The strict regimes follow by taking logarithms in \eqref{eq:crossing-asymp}. In the window \eqref{eq:rec-window}, $u=B(x)/\sigma^2\sim\log n$ and
\[
 np_\sigma\sim\frac{m(x)}{2\sqrt\pi}\frac{ne^{-u}}{\sqrt u}
             \longrightarrow\frac{m(x)e^{-c}}{2\sqrt\pi}.
\]
Substitution in \eqref{eq:recovery-prob} proves the claimed limit.
\end{proof}

\section{SDP Tightness and the Population Relaxation Gap}\label{sec:mechanism}

To improve on the best discrete alignment we correlate perturbations across layers near a facet. A quantitative comparison transfers this gain to the sample and later converts a tightness certificate into a population bound.

\subsection{Bounds Relating Sample and Population Optima}\label{sec:compare}
\begin{prop}\label{prop:sample-population-comparison}
Take $n$ pairwise independent observations with common law $\mu$ and $\E\norm Y^2\le M$. Use orthonormal coordinates on an $r$-dimensional Euclidean subspace containing the observations almost surely. The subspace may be affine, and one may always use $\R^L$. Write $\tightprob=\PP(\Dv=\Sv)$. Then
\[
 \tightprob\{S(\mu)-D(\mu)\}\le
 [4(r+M)+4r\,3^r]\,n^{-1/(2r+4)} .
\]
\end{prop}
\begin{proof}
On the tight event the sum of the absolute errors of the two normalized roots bounds $S(\mu)-D(\mu)$. For a grid of size $k$, diameter $B_0$, and mean error $e$, the estimate in the proof of Theorem~\ref{th:empirical-limits} gives $\tightprob(S(\mu)-D(\mu))\le4e+B_0\sqrt{(k-1)/n}$. Take the point of the affine subspace nearest $0$ as coordinate origin, so the coordinate norm is at most $\norm y$. Set $R=n^{1/(2r+4)}$, $m=\lceil R\rceil$. Map points outside the radius-$m$ ball to this origin and approximate the rest on the grid of spacing $1/m$ in $[-m,m]^r$. The grid has at most $(2m^2+1)^r$ points and diameter at most $2rm$. The pointwise error is at most $(r+\norm y^2)/m$. The bound follows from $R\le m\le2R$, $2m^2+1\le9R^2$ and $\sqrt n=R^{r+2}$.
\end{proof}

Since $S(\mu)+D(\mu)\le2\sqrt M$, the proposition also gives $\tightprob\Gamma(\mu)\le C_{r,M}n^{-1/(2r+4)}$ under the same hypotheses.

\subsection{Feasible Perturbations near an Orbit Facet}\label{sec:slabs}
For a law $\mu$ on $V$ with finite first moment, fold observations in a unit direction $v$ attaining $D(\mu)$. For a shift $g\ne0$ of order $d$, the projection loss $s(w)=\ip v{(I-R_g)w}$ is small near a tie. Proposition~\ref{prop:common-kernel} correlates perturbations there using common edge probabilities on $\{0,g,-g\}$. This ensures simultaneous Fourier feasibility. Independent block constructions could produce negative probabilities after inversion. For $N$ logarithmic layers the sharp spectral growth is $N^{2/d}$ when $d\ge3$ (Theorem~\ref{th:ordered-gram}). For $d=2$ a constant kernel gives $N$.
\begin{theorem}\label{th:facet-mass}
Assume $\E\norm Y<\infty$. Let $v$ be a unit maximizer in \eqref{eq:droot} and $W=W_v(Y)$ a folding as in Lemma~\ref{lem:optimal-folding}. Suppose there is a point $w_0$ with $R_gw_0\ne w_0$. Assume that for every sufficiently small $r_0>0$ there exist $\delta,c,C>0$ such that, for all $j\ge0$,
\begin{equation}\label{eq:slabs}
 c\delta e^{-j}\le\PP\{\norm{W-w_0}\le r_0,\
 \delta e^{-j-1}<s(W)\le\delta e^{-j}\}\le C\delta e^{-j}.
\end{equation}
Then $S(\mu)^2>D(\mu)^2$. This includes the case $d=2$.
\end{theorem}
\begin{proof}
Use the first $N$ layers in \eqref{eq:slabs}, indexed by $0\le j<N$, and one inactive cell for the rest. Choose $r_0$ small as specified below, independently of $N$. Write $m_j,w_j$ for each active layer's mass and conditional mean and put $q=\delta e^{-N}$. By convexity $w_j$ stays in the ball and $0\le s(w_j)\le\delta e^{-j}$. Set
\[
 b_j=e^{2(j-N)},\qquad h_j=\frac{b_j}{1+b_j},\qquad
 \eta_j=\sqrt{h_j(1-h_j)}=\frac{e^{j-N}}{1+b_j}.
\]
The inactive cell has height zero. Then $m_jh_js(w_j)\le Cq^2$ and $m_j\eta_j\ge cq/2$. The log odds $\log(h_j/(1-h_j))$ differ by $2(i-j)$ between layers $i,j$.

Factor the joint feasible matrix from Proposition~\ref{prop:common-kernel}, including the inactive cell, as $X_{ij}=U_i^*U_j$ with isometries $U_i$. For the folding $W=R_{a(Y)}Y$ with cell index $j(W)$, the family $(U_jR_a)_{j,a}$ is admissible in \eqref{eq:sroot} because its cross-blocks $R_{-a}X_{ij}R_b$ are convex combinations of shifts. The pointwise maximum includes $U_{j(W)}R_{a(Y)}$. Projecting along $\E[U_{j(W)}W]$ (taking zero if the mean vanishes) gives $J:=\|\E[U_{j(W)}W]\|^2\le S(\mu)^2$.

The first term of \eqref{eq:common-cross} replaces $w_j$ by $(1-h_j)w_j+h_jR_gw_j$. Expansion about $D(\mu)v$ bounds its loss by $2D(\mu)\sum_j m_jh_js(w_j)$. For the second term use the ball in \eqref{eq:kernel-local-gain}. For $d\ge3$ the kernel's real part at $2(i-j)$ is at least $c_d(1+2|i-j|)^{-(1-2/d)}$, and at $d=2$ it equals one. Summing over active pairs gives, for constants $c_1,c_2>0$ independent of $N$,
\[
 J-D(\mu)^2\ge q^2\{c_1 N^2(1+2N)^{-(1-2/d)}-c_2N\}.
\]
The positive term inside the braces grows as $N^{1+2/d}$. Choosing a sufficiently large finite $N$ gives strict improvement.
\end{proof}

The required mass bounds can often be checked before folding.
\begin{cor}\label{cor:unfolded-mass}
In Theorem~\ref{th:facet-mass}, denote by $A_j$ the set of row vectors defined in \eqref{eq:slabs}. Suppose that for each sufficiently small $r_0>0$ there exist $\delta,c,C>0$ such that at every point of every $A_j$ the identity shift uniquely maximizes $h\mapsto\ip v{R_hy}$, and
\[
 \mu(A_j)\ge c\delta e^{-j},\qquad
 \sum_{h\in G}\mu(R_h^{-1}A_j)\le C\delta e^{-j}\quad (j\ge0).
\]
Then $\Gamma(\mu)>0$.
\end{cor}
\begin{proof}
On $\{Y\in A_j\}$ the winning shift is the identity, and $\{W\in A_j\}\subseteq\bigcup_h\{R_hY\in A_j\}$. These inclusions give \eqref{eq:slabs} regardless of ties outside the layers.
\end{proof}

\subsection{The Supercritical Relaxation Gap}\label{sec:supercritical-proof}
We now apply the construction to a facet minimizing $B_g/\beta_g$.
\begin{prop}\label{prop:gap-bounds}
Let $L\ge3$ and $x\in V$ be fixed, with $x$ aperiodic. Use \eqref{eq:model}.
For each fixed $q>A(x)$ there exist $0<b<q$ and constants $k,a,C,\sigma_0>0$ such that for all $0<\sigma<\sigma_0$,
\begin{align}
 \Gamma_\sigma&\ge k\exp\{-2\exp(b/\sigma^2)\},\label{eq:geo-witness-main}\\
 \PP\{\Dv=\Sv\}&\le C\exp\{-a\exp(q/\sigma^2)\}
 \quad \text{if } n\ge\exp\{\exp(q/\sigma^2)\}.\label{eq:geo-sample-main}
\end{align}
The probability bound assumes pairwise independence within the sample. For every fixed $X>0$, we also have
\begin{equation}\label{eq:geo-pop-main}
 \limsup_{\sigma\downarrow0}\sigma^2\log\log(X/\Gamma_\sigma)\le A(x).
\end{equation}
\end{prop}

\begin{proof}
Fix $q>A(x)$. The point on a facet nearest to $x$ may be fixed by the competing shift. We first approximate it by points where a perturbation has strictly positive gain.

Take a minimizing $g\in\mathcal G_x$ in \eqref{eq:facet-cost}, $\beta=2/\ord(g)$, and let $p$ be the projection of $x$ onto $F_g$. A vector fixed by $R_g$ is constant on each of its $\gcd(g,L)$ cycles. Thus $\Fix(R_g)$ has dimension $\gcd(g,L)-1$ in $V$ and codimension $L-\gcd(g,L)\ge2$, so it cannot contain $N_g^\perp$. Choose $u\notin\Fix(R_g)$ in a relative ball of $F_g$ where only the identity and $g$ tie. For small $s>0$, $w=p+su$ approaches $p$ with strict margins against every shift other than $0,g$. At most one $s$ has $R_gw=w$. Since $B_g/\beta=A(x)<q$, choose such a nonfixed $w$ and $b$ so that $B_*=\norm{w-x}^2/2$ satisfies $B_*/\beta<b<q$. Choose $\varepsilon>0$ small enough that $\beta b> B_*+3\varepsilon$ and $(1+\beta)b>2(B_*+\varepsilon)$. This is possible because $0<\beta\le1$.

Put $t=\sigma^{-2}$ and $v=v_\sigma\to v_0$ as in Lemma~\ref{lem:pop-direction}. Choose $B(w,r_0)$ small enough for Theorem~\ref{th:facet-mass}. The strict margins against all other labels persist near $(v_0,w)$, so the identity wins where $\ip{u_v}z>0$ for $u_v=v-R_{-g}v$. For $v$ close to $v_0$, $\norm{u_v}$ is bounded above and away from zero, and its zero hyperplane passes within $r_0/2$ of $w$. In the normal coordinate $\ip{u_v}z$, balls centered at the projection of $w$ with radii $r_0/2$ and $2r_0$ bound the slices from inside and outside. Thus for some fixed $\delta>0$ each layer $s_1<\ip{u_v}z\le s_2$, $0\le s_1\le s_2\le\delta$, has volume between uniform positive multiples of $s_2-s_1$.

Write $j_\sigma=(2\pi)^{-(L-1)/2}\sigma^{-(L-1)}$, $B_+=B_*+\varepsilon$ and $B_-=B_*-\varepsilon$. Since $x$ is a nearest orbit center to $w\in C_x$, shrinking $r_0$ gives $\norm{z-x}^2/2\le B_+$ and $\min_h\norm{z-R_hx}^2/2\ge B_-$ on the ball. For $s_2=\delta e^{-j}$, $s_1=s_2/e$, bound the folded mass $m_j$ below by the original layer mass and above by the sum over its cyclic preimages, as in Corollary~\ref{cor:unfolded-mass}. The volume estimates then give constants $c_-,c_+>0$ independent of $t,j$ such that
\begin{equation}\label{eq:geom-bin-mass}
 \ell_t\,\delta e^{-j}\le m_j\le u_t\,\delta e^{-j},\qquad
 \ell_t=j_\sigma c_- e^{-B_+t},\qquad u_t=j_\sigma c_+ e^{-B_-t}.
\end{equation}

Retain the two mass bounds in \eqref{eq:geom-bin-mass} in the proof of Theorem~\ref{th:facet-mass}. That proof chooses the spatial ball before the number of layers $N$. Hence there is a constant $c_0>0$, independent of $N,t$, such that
\begin{equation}\label{eq:geom-budget-main}
 \Gamma_\sigma\ge
  (\delta e^{-N})^2 N\bigl(c_0\ell_t^2 N^\beta-2D(\mu_\sigma)u_t\bigr).
\end{equation}
Take $N=\lceil e^{bt}\rceil$. By \eqref{eq:geom-bin-mass},
\[
 \frac{\ell_t^2N^\beta}{u_t}\ge\frac{c_-^2}{c_+}j_\sigma e^{(\beta b-2B_++B_-)t},
 \qquad
 \ell_t^2N^{1+\beta}\ge c_-^2j_\sigma^2e^{((1+\beta)b-2B_+)t}.
\]
Both lower bounds diverge by the choice of $\varepsilon$ and the lower bound on $j_\sigma$ for $\sigma\le1$. Since $D(\mu_\sigma)\le\E\norm Y$ stays bounded, the first bound absorbs the loss in \eqref{eq:geom-budget-main} into half the gain. The remaining factor $(c_0/2)\ell_t^2N^{1+\beta}$ diverges by the second bound, and $N\le e^{bt}+1$ gives \eqref{eq:geo-witness-main}.

Put $\tightprob=\PP(\Dv=\Sv)$. The squared-gap bound following Proposition~\ref{prop:sample-population-comparison} gives $\tightprob\Gamma_\sigma\le C_1 n^{-\alpha}$ with $\alpha=(2L+4)^{-1}$, uniformly at small noise by the Gaussian second moment. Thus for $\log n\ge e^{qt}$,
\[
 \tightprob\le(C_1/k)\exp\{2e^{bt}-\alpha e^{qt}\}
       \le(C_1/k)\exp\{-(\alpha/2)e^{qt}\}
\]
for all sufficiently large $t$, since $\alpha e^{qt}/(2e^{bt})=(\alpha/2)e^{(q-b)t}\to\infty$. This proves \eqref{eq:geo-sample-main}.

Both roots tend to $\|x\|$ by $W_1$ continuity at the point mass, so $\Gamma_\sigma\to0$. Taking two logarithms in \eqref{eq:geo-witness-main} bounds the limit superior in \eqref{eq:geo-pop-main} by $b<q$. Let $q\downarrow A(x)$.
\end{proof}

If the lower limit in \eqref{eq:supercritical-gap} exceeds $A(x)$, choose $q$ strictly between them and apply \eqref{eq:geo-sample-main} along the entire sequence. This proves the strict gap implication of Theorem~\ref{th:sharp-boundary}.

\subsection{A Certificate for Unique Tightness}\label{sec:certificate}
The gain in \eqref{eq:geom-budget-main} uses two layer masses and the loss one. Their ratio retains a Gaussian cost and $N^{\beta_g}$. Appendix~\ref{app:matching} groups Gram vectors into $O(1+\log n)$ radius bins. Up to the slack in \eqref{eq:facet-slack-scale}, the resulting competition is governed by $e^{-B_g/\sigma_n^2}(\log n)^{\beta_g}$. Taking logarithms explains the ratio $B_g/\beta_g$.

Let $W_i$ be optimally aligned observations, $m=\sum_iW_i$ and $D_n=\|m\|=\sqrt{\Dv}$. For a competing feasible matrix in the aligned coordinates, write $X_{ij}=U_i^*U_j$ and $z=\sum_iU_iW_i$. Its score is $\|z\|^2$. Appendix~\ref{app:gram-energy} derives the identity
\[
 D_n^2-\|z\|^2=(2R-1)E+2\mathcal E_{\mathrm{slack}}-\|z-\bar U m\|^2 .
\]
By \eqref{eq:one-row-change} each row has, almost surely, a positive baseline margin given by its smallest normalized projection loss. The map $\bar U$ averages the isometries with weights proportional to these baselines, $R$ is their sum divided by $D_n$, and $E=D_n^2-\|\bar U m\|^2$. The nonnegative slack energy records the excess margins.

The direction $m/D_n$ depends on all rows. Lemma~\ref{lem:block-transfer} integrates over it using the density of the complementary tangential sum. This transfers all layer counts before any choice of rows or weights based on $X$. Lemma~\ref{lem:weighted-bins} uses the slack to bound correlations across bins. Separate area bounds control facet intersections, and Fourier transport on the support of $x$ handles redundant normals.

Uniformly over feasible matrices, \eqref{eq:uniform-residual} bounds the squared residual by $\varepsilon_n(E+\mathcal E_{\mathrm{slack}})$ with $\varepsilon_n\to_p0$ and $R\to_p1$. With high probability, equality forces $E=0$, hence every aligned block is the identity by Proposition~\ref{prop:matching-budget}. This proof of \eqref{eq:subcritical-tightness} uses no population gap estimate.

\subsection{The Double-Logarithmic Population Rate}\label{sec:inversion}
To complement Proposition~\ref{prop:gap-bounds}, use Proposition~\ref{prop:sample-population-comparison} at sizes $n_c(t)=\lceil\exp(\exp(ct))\rceil$. For marginal laws $\nu_t$ on $\R^L$, put $g(t)=\Gamma(\nu_t)$ and $\tightprob(t)=\PP(\Dv=\Sv)$ under a sampling law with this marginal at each $n,t$.

\begin{lemma}\label{lem:gap-inversion}
Suppose the laws $\nu_t$ have uniformly bounded second moments and, at each $t$, the rows are pairwise independent with the same law. Fix $A>0$ and assume the following.
\begin{enumerate}
\item For every $0<c<A$ there exists $p_c>0$ such that $\pi_{n_c(t)}(t)\ge p_c$ for all sufficiently large $t$.
\item For every $q>A$ there exist $0<b<q$, $k>0$, and a real function $J(t)$ such that for all sufficiently large $t$,
$\displaystyle g(t)\ge k t^{-2}e^{-2J(t)},\quad J(t)\le e^{bt}$.
\end{enumerate}
Then, for every fixed $X>0$,
\[
 \lim_{t\to\infty}\frac1t\log\log\frac{X}{g(t)}=A.
\]
\end{lemma}
\begin{proof}
Fix $0<c<A$ and $a=(2L+4)^{-1}$. Apply Proposition~\ref{prop:sample-population-comparison} and its squared-gap bound at $n=n_c(t)$. The uniform moment bound and $\pi_{n_c(t)}(t)\ge p_c$ give $g(t)\le C_c n_c(t)^{-a}\to0$. The second hypothesis gives positivity, so $X/g(t)>1$ eventually. Since $n_c(t)\ge\exp(\exp(ct))$, eventually $\log(X/g(t))\ge a e^{ct}+\log(X/C_c)\ge(a/2)e^{ct}$, giving a lower limit of at least $c$. In the opposite direction the second assumption gives
$\log(X/g(t))\le\log(X/k)+2\log t+2e^{bt}\le C_{X,k,b}e^{bt}$, so the upper limit is at most $b<q$. Letting $c\uparrow A$ and $q\downarrow A$ gives the equality.
\end{proof}

\begin{proof}[Proof of Theorem~\ref{th:population-rate}]
Set $t=\sigma^{-2}$ and apply Lemma~\ref{lem:gap-inversion} to the family $\nu_t=\mu_{t^{-1/2}}$. At each $n,t$ use an auxiliary sample of independent draws from this law. Fix $0<c<A(x)$. Rounding gives $\log\log n_c(t)/t\to c$. If unique tightness failed to have probability tending to one, some $t_j\to\infty$ would have failure probability bounded away from zero. Pass to a subsequence with strictly increasing $n_c(t_j)$. For $n=n_c(t_j)$ set $\sigma_n=t_j^{-1/2}$ and for every other $n$ set $\sigma_n=1/n$. Then $\sigma_n\to0$ and $\limsup_n\sigma_n^2\log\log n\le c$, contradicting \eqref{eq:subcritical-tightness}. Thus $\pi_{n_c(t)}(t)\ge1/2$ eventually. Gaussian second moments are bounded for $t\ge1$, and \eqref{eq:geo-witness-main} gives the second hypothesis of Lemma~\ref{lem:gap-inversion} with $J(t)=e^{bt}$. Apply it with $X=\norm x^2$. This proves \eqref{eq:population-rate} for the marginal law, independently of how samples of different sizes are coupled.

For any $0<c<A(x)$, \eqref{eq:population-rate} gives, for all sufficiently small $\sigma$,
\[
 0<\Gamma_\sigma\le\|x\|^2\exp\{-\exp(c/\sigma^2)\}
        =o\!\left(\sigma^3 e^{-B(x)/\sigma^2}\right).
\]
The last comparison follows by taking logarithms. Now \eqref{eq:gain-asymp} and $S(\mu_\sigma)^2-\|x\|^2=G_\sigma+\Gamma_\sigma$ give \eqref{eq:negligible}.
\end{proof}

\Needspace{6\baselineskip}
\subsection{Positive Densities and Strict Relaxation Gaps}\label{sec:density-proof}
For a fixed law, we apply the perturbation at a facet of a maximizing direction.
\begin{proof}[Proof of Theorem~\ref{th:positive-density}]
For a unit $b\in V$ the orbit scores $\ip b{R_hy}$ sum to zero, and their maximum is positive near $y=b$. Positive density gives that ball positive mass, hence $D(\mu)>0$. For a maximizing unit direction $v$, Lemma~\ref{lem:optimal-folding} now gives $v=\E W/D(\mu)\in V$. If a nonidentity shift fixed $v$, it would fix $Y$ almost surely by the same lemma, although its fixed space is a proper subspace of $V$. Thus $v$ is aperiodic.

Choose $v'=R_{-g}v$ nearest to $v$ among the other orbit points, and put $u=v-v'$. By \eqref{eq:midpoint-margins} with $x=v$, the midpoint $(v+v')/2$ lies in $u^\perp$ with all third-label margins strict. The cycle count in Section~\ref{sec:supercritical-proof} gives $\operatorname{codim}_V\Fix(R_g)\ge2$. A small tangential displacement therefore gives $w_0\in u^\perp$ with $R_gw_0\ne w_0$ and the same strict margins.

In any sufficiently small ball $B(w_0,r_0)$ the identity wins wherever $s=\ip uy>0$. For $0\le s\le\delta<r_0\norm u/2$ the tangential slices are balls of radii between $\sqrt3\,r_0/2$ and $r_0$, and the volume element is $ds\,d\xi/\norm u$ in orthonormal tangential coordinates $\xi$. Each slab $a<s\le b$ in this range thus has volume comparable to $b-a$. The density is bounded above and away from zero on the closed ball and its finitely many shifts. Taking $b=\delta e^{-j}$ and $a=b/e$ gives both bounds in Corollary~\ref{cor:unfolded-mass}. Theorem~\ref{th:empirical-limits} gives the sample conclusion, and every stated Gaussian law satisfies the density and moment assumptions.
\end{proof}

\section{Discussion}\label{sec:scope}
A single observation crossing an orbit bisector can destroy recovery. Loss of tightness occurs on a larger scale governed by correlations across layers near an orbit facet. The two population gaps quantify the disparity even when both sample inequalities are eventually strict.

The critical window at $\sigma_n^2\log\log n\to A(x)$ and the prefactor of $\Gamma_\sigma$ remain open. The subcritical certificate uses mutual independence to control the empirical direction and tangential densities. Whether pairwise independence suffices is unknown. Varying the signal or its length would require uniform control of near ties and orbit geometry. Sharp tightness thresholds for general finite groups also remain open.

\clearpage
\appendix

\section{A Feasible Perturbation across Fourier Modes}\label{app:kernel}
\subsection{Label Matrix Formulations and Uniqueness}\label{app:normalization}
In the conference formulation of \citet[Eq.~(12)]{BCSZ}, the label matrix $U$ is symmetric, positive semidefinite and entrywise nonnegative, with $U_{ii}=I_L/L$ and unit total mass in every block. Let $\bar U$ be its average over simultaneous shifts of both label indices and $p_{ij}(g)$ the mass of block $(i,j)$ on $b-a=g$. For $C_{ia,jb}=\ip{R_{-a}y_i}{R_{-b}y_j}$,
\[
 \bar U_{ia,jb}=\frac{p_{ij}(b-a)}{L},\qquad
 \sum_{i,j,a,b} C_{ia,jb}\bar U_{ia,jb}
 =\sum_{i,j,g}p_{ij}(g)\ip{y_i}{R_{-g}y_j}.
\]
Each difference occurs $L$ times with the same coefficient $C_{ia,jb}$. Thus averaging preserves the score, $X=L\bar U$ is feasible in \eqref{eq:values}, and every feasible $X$ lifts to $U=X/L$.

The identity diagonal blocks give $\operatorname{rank}X\ge L$. At rank $L$, write $X_{ij}=P_i^{\mathsf T}P_j$ with square orthogonal factors and choose their common basis so that $P_1=I_L$. Each $P_i=X_{1i}$ is nonnegative and orthogonal, hence a permutation matrix by disjointness of its column supports. Circulancy makes it a shift, so $X=X^s$ for some labeling. For a rank-$L$ matrix $U$ in the unaveraged fixed-diagonal model, the same factorization of $LU$ gives general permutation matrices $P_i$. If $a_i(t)$ indexes the unit entry in row $t$ of $P_i$, then the score of $U$ is $L^{-1}\sum_{t\in G}\|\sum_i R_{-a_i(t)}y_i\|^2\le\Dv$. Conversely, at tightness any best labeling gives the rank-$L$ optima $X^s$ and $X^s/L$ in the respective models.

For uniqueness, suppose $X^s$ is the only relative optimum. The average of any optimal $U$ is $X^s/L$, so nonnegativity forces $U$ to vanish off its support. Positive semidefiniteness and the fixed diagonal bound each surviving entry by $1/L$. Unit block mass then forces all $L$ entries on that difference to equal $1/L$. Conversely, distinct relative optima have distinct lifts. Thus the two models agree on unique tightness as well as on the existence of a rank-$L$ optimum.

The first preprint version instead requires each diagonal block to be diagonal with trace one.\footnote{See \href{https://arxiv.org/abs/1308.5256v1}{arXiv:1308.5256v1}, Eq.~(8).} Averaging again gives $I_L/L$ and preserves the relaxed value. At tightness, for each best labeling $s$ the vectors $u^t_{ia}=\one_{\{a=-s_i+t\}}$, $t\in G$, give feasible rank-one optima $u^t(u^t)^{\mathsf T}$ of value $\Dv$ with distinct diagonal supports. Unique tightness above applies to the relative and fixed-diagonal models.

\subsection{A Common Distribution of Relative Shifts on Each Edge}
With $f_k(a)=L^{-1/2}e^{2\pi ika/L}$ we have $R_{-g}f_k=e^{2\pi ikg/L}f_k$. For circulant blocks $X_{ij}(a,b)=p_{ij}(b-a)$ the Fourier entries and their inverse are
\begin{equation}\label{eq:fourier}
 T^{(k)}_{ij}=\sum_{s\in G}p_{ij}(s)e^{2\pi iks/L},\qquad
 p_{ij}(s)=\frac1L\sum_{k=0}^{L-1}T^{(k)}_{ij}e^{-2\pi iks/L}.
\end{equation}

We need a single kernel, chosen before the layers and their heights, whose correlations can be realized without violating any of the edge probabilities.
\begin{prop}\label{prop:common-kernel}
Fix a shift $g$ of order $d\ge2$ and put $\alpha=1-2/d$. There is a positive definite kernel $k=k_{\mathrm R}+i k_{\mathrm I}$ on $\R$, depending only on $d$, with real and imaginary parts $k_{\mathrm R}$ and $k_{\mathrm I}$, respectively, and with $k(0)=1$ and $k(-t)=\overline{k(t)}$. With this kernel fixed, for any finite family of heights $0\le h_i\le1/2$, there are probability vectors $p_{ij}$ supported on $\{0,g,-g\}$ such that $X_{ij}=\sum_s p_{ij}(s)R_{-s}$ form a real feasible matrix of \eqref{eq:values}. The same $p_{ij}$ give every Fourier block, with $T^{(L-k)}=\overline{T^{(k)}}$ (indices modulo $L$), and $p_{ii}=\delta_0$.

Let $\eta_i=\sqrt{h_i(1-h_i)}$, $P_i=(1-h_i)I+h_iR_g$, and $\ell_i=\log(h_i/(1-h_i))$ for $h_i>0$. For $d\ge3$, setting $\gamma=\tan(\pi/d)$ gives
\begin{equation}\label{eq:kenv}
 k_{\mathrm R}(t)\pm\gamma k_{\mathrm I}(t)\le e^{\mp t/2},\qquad
 k_{\mathrm R}(t)\ge c_d(1+|t|)^{-\alpha},\qquad |k_{\mathrm I}(t)|\le C_d k_{\mathrm R}(t).
\end{equation}
For $d=2$ take $k=1$ and $\gamma=0$. In both cases, for real $x,y$ and the bilinear form in \eqref{eq:kernel-bilinear},
\begin{equation}\label{eq:common-cross}
 \ip{x}{X_{ij}y}=\ip{P_i x}{P_j y}+
 \eta_i\eta_j B_{k(\ell_i-\ell_j)}(x,y),
\end{equation}
where the last term is set to zero if either height vanishes. If $R_gw_0\ne w_0$, some ball about $w_0$ satisfies, for any $x,y$ in it and every $t\in\R$,
\begin{equation}\label{eq:kernel-local-gain}
 B_{k(t)}(x,y)\ge \tfrac12 k_{\mathrm R}(t)\norm{(I-R_g)w_0}^2 .
\end{equation}
\end{prop}
\begin{proof}
First suppose $d\ge3$. Put $\phi=\pi/d$ and $\nu=1-1/d$. For $a\in\{\alpha,\nu\}$ set $b_a=(2a\gamma)^{-1}$ and $u_a(t)=(1+i b_a t)^{-a}$. This is the characteristic function of $-b_a Z$ for $Z$ of gamma law with shape $a$ and unit rate. The kernel $v(t)=e^{-|t|}$ has Gram vectors $e^{-s}\one_{(0,e^{2s}]}$ in $L^2(\R)$ at parameter $s$. For $0<\eta<1$, to be chosen below, consider the positive definite mixture
\[
 k(t)=(1-\eta)v(t)+\tfrac{\eta}{2}\bigl(u_\alpha(t)+u_\nu(t)\bigr).
\]
For $t>0$ write $r_a=(1+b_a^2t^2)^{-a/2}$, $\theta_a=a\arctan(b_at)$ and $Y_a=\Real u_a+\gamma\Imag u_a=r_a\cos(\theta_a+\phi)/\cos\phi$. Since $\alpha\pi/2+\phi=\pi/2$,
\[
 Y_\alpha\cos\phi=r_\alpha\sin\!\bigl(\alpha\arctan(1/(b_\alpha t))\bigr)
 \le \alpha/(b_\alpha t).
\]
Since $\cos(\nu\pi/2+\phi)<0$, we have $Y_\nu\le-c\,t^{-\nu}$ for large $t$. As $\nu<1$, choose $T$ such that $Y_\alpha+Y_\nu\le0$ for $t\ge T$. Set $\eta=e^{-T/2}/2$. On $0\le t\le T$ both $Y_a\le1$, so with $u=e^{-t/2}$ the bound $\eta(1+u)\le u$ yields $(1-\eta)u^2+\eta\le u$. Together with the bound for $t\ge T$ this proves $k_{\mathrm R}+\gamma k_{\mathrm I}\le e^{-t/2}$. On the same half-line, $\Real u_a-\gamma\Imag u_a\le1+\gamma a\arctan(b_at)\le1+t/2\le e^{t/2}$. Conjugate symmetry gives both bounds for $t<0$. The absolute arguments of the branches are at most $\nu\pi/2<\pi/2$, and $\Real u_\alpha\ge r_\alpha\cos(\alpha\pi/2)$. These estimates give the remaining assertions of \eqref{eq:kenv}.

At frequency $m$ put $\theta=2\pi mg/L$ and $\chi=e^{i\theta}$. If $\chi\ne1$, set $c_m=\gamma\cot(\theta/2)$. The nontrivial $d$th roots of unity give $|c_m|\le1$, so $k_{\mathrm R}+i c_m k_{\mathrm I}$ is a convex mixture of $k,\bar k$. Choose unit vectors $v_s^{(m)}$ with $\ip{v_s^{(m)}}{v_t^{(m)}}=(k_{\mathrm R}+i c_m k_{\mathrm I})(s-t)$, using the complex inner product conjugate-linear in its first entry. For a characteristic function these are $e^{-is\xi}$ in the $L^2$ space of its law, and mixtures use orthogonal sums with square-root weights. Take the frequency Gram vectors
\[
 q_i^{(m)}=
 \left(1-h_i+h_i\bar{\chi},\
 \sqrt{2(1-\cos\theta)}\,\eta_i v_{\ell_i}^{(m)}\right).
\]
Use $(1,0)$ for $h_i=0$ and the constant vector $1$ for $\chi=1$. These vectors have norm one. For two positive heights put $t=\ell_i-\ell_j$ and $r=\eta_i\eta_j$. For each $m$ the Gram entry $\ip{q_i^{(m)}}{q_j^{(m)}}$ equals $p_{ij}(0)+\chi p_{ij}(g)+\bar\chi p_{ij}(-g)$ with
\begin{align*}
 p_{ij}(0)&=(1-h_i)(1-h_j)+h_i h_j+2r k_{\mathrm R}(t),\\
 p_{ij}(g)&=h_i(1-h_j)-r\bigl(k_{\mathrm R}(t)-\gamma k_{\mathrm I}(t)\bigr),\\
 p_{ij}(-g)&=h_j(1-h_i)-r\bigl(k_{\mathrm R}(t)+\gamma k_{\mathrm I}(t)\bigr).
\end{align*}
Indeed $2(1-\cos\theta)c_m=2\gamma\sin\theta$, giving the coefficients of $\chi$ and $\bar\chi$ in \eqref{eq:fourier}. The ratios $h_i(1-h_j)/r$ and $h_j(1-h_i)/r$ equal $e^{t/2}$ and $e^{-t/2}$. Thus \eqref{eq:kenv} gives nonnegativity, and the three entries sum to one. With a zero height the displayed formulas hold with the $r k_{\mathrm R},r k_{\mathrm I}$ terms set to zero. At equal heights they give $\delta_0$.

For $d=2$, all characters of $g$ are $1$ or $-1$. Use the constant vector $1$ for the former and $(1-2h_i,2\eta_i)$ for the latter. The common mass of the nonidentity shift is
\[
 p_{ij}(g)=\bigl(\sqrt{h_i(1-h_j)}-\sqrt{h_j(1-h_i)}\bigr)^2\in[0,1],
 \qquad p_{ij}(0)=1-p_{ij}(g).
\]
In both cases the coefficients are real with $p_{ji}(s)=p_{ij}(-s)$. Their Fourier transforms are the Gram matrices just constructed, their zeroth transform is $\one\one^{\mathsf T}$, and $p_{ii}=\delta_0$. Inverting the unitary Fourier change of basis therefore gives a real positive semidefinite $X$ with diagonal blocks $I_L$ and the stated common convex combination on every edge.

Collecting the three spatial coefficients (the two shift terms coincide for $d=2$) gives \eqref{eq:common-cross} with
\begin{equation}\label{eq:kernel-bilinear}
 B_z(x,y)=2\Real z\,\ip{x}{y}
  -(\Real z-\gamma\Imag z)\ip{x}{R_{-g}y}
  -(\Real z+\gamma\Imag z)\ip{x}{R_g y}.
\end{equation}
Thus $B_{k(t)}(w_0,w_0)=k_{\mathrm R}(t)\norm{(I-R_g)w_0}^2$. Moreover $|B_{k(t)}(x,y)|\le C_d k_{\mathrm R}(t)\norm{x}\norm{y}$. Bilinearity now gives \eqref{eq:kernel-local-gain} on one ball for all $t$.
\end{proof}

\Needspace{6\baselineskip}
\section{Sharp Spectral Bounds for Ordered Gram Matrices}\label{app:spectrum}
The next bound controls the collective effect of correlations across scales.
\begin{theorem}\label{th:ordered-gram}
Let $d\ge3$ and $N\ge1$ be integers and $\gamma=\tan(\pi/d)$. Let $C$ range over positive semidefinite Hermitian $N\times N$ matrices with $C_{ii}\le1$ and $\Real C_{ij}+\gamma\Imag C_{ij}\le e^{-(i-j)}$ for $i>j$. For constants $c_d,K_d>0$ depending only on $d$,
\[
 c_d N^{2/d}\le\sup_C\lambda_{\max}(C)\le K_d N^{2/d}.
\]
The lower bound holds even with $C_{ii}=1$ for all $i$.
\end{theorem}

Lemma~\ref{lem:weighted-bins} needs the next analytic bound with $\gamma=\gamma_g>\tan(\pi/\ord(g))$ at facets of order at least three.

\begin{lemma}\label{lem:strip-growth}
Suppose $\gamma>0$, $B\ge1$ and $F$ is analytic on the unit disk with $\Real F\ge1$ and $F(0)\in[1,B]$ real. If $\Real F(u)+\gamma\Imag F(u)\le B$ for $0\le u<1$, then
\begin{equation}\label{eq:strip-power}
 |F(u)|\le C_\gamma B(1-u)^{-2\arctan(\gamma)/\pi},\qquad 0\le u<1,
\end{equation}
where $C_\gamma$ depends only on $\gamma$.
\end{lemma}
\begin{proof}
Put $a_0=\pi/2$. On $|\Imag s|<a_0$, use the right half-plane logarithm to define $H=U+iV=\log(F(\tanh(s/2))-iB/\gamma)$. Here $\tanh(s/2)$ maps the strip onto the disk and $(0,\infty)$ onto $(0,1)$. Then $|V|<a_0$, and the slanted bound on the radius gives $V(x)\le-\arctan(1/\gamma)$ for $x\ge0$. For $0<a<a_0$, the Cauchy--Riemann equations give
\[
 \frac{d}{dx}\frac1a\int_{-a}^0 U(x+iy)\,dy
 =\frac{V(x)-V(x-ia)}a\le\frac{\arctan\gamma}{a}.
\]
Since $e^{-a_0}\le|e^{iH}|\le e^{a_0}$, Cauchy's estimate on a disk of radius $(a_0-|y|)/2$ gives $|H'(x+iy)|\le 2e^{2a_0}/(a_0-|y|)$. Integrating vertically and then averaging bounds the difference of $U(x)$ and its vertical average by
\[
 \frac{2e^{2a_0}}a\int_{-a}^0\frac{a+y}{a_0+y}\,dy\le 2e^{2a_0}.
\]
Integrating the derivative bound for the average from $0$ to $x$ and letting $a\uparrow a_0$ yields $U(x)\le U(0)+4e^{2a_0}+2x\arctan(\gamma)/\pi$. Substitute $x=\log((1+u)/(1-u))$ and use $|F(0)-iB/\gamma|\le B(1+1/\gamma)$. Exponentiating and adding $B/\gamma$ gives \eqref{eq:strip-power}.
\end{proof}

\begin{proof}[Proof of Theorem~\ref{th:ordered-gram}]
Write $C_{ij}=\ip{v_i}{v_j}$. For real $a_i\ge0$ put $x_i=a_iv_i$, $E=\sum_i a_i^2>0$ and
\begin{equation}\label{eq:ordered-polynomial}
 P(z)=E^{-1}\!\left(\sum_i\norm{x_i}^2+2\sum_{i>j}z^{i-j}\ip{x_i}{x_j}\right),\qquad F=1+P .
\end{equation}
On $|z|=1$, $\Real P(z)=E^{-1}\norm{\sum_i\bar z^{\,i}x_i}^2$. Thus $\Real F\ge1$ in the disk and $1\le F(0)\le2$. For $0\le u<1$, multiply the directed inequalities by $u^{i-j}a_i a_j$ and sum. Since $\sum_{i-j=k}a_i a_j\le E$ for $k\ge1$, this gives $\Real F(u)+\gamma\Imag F(u)\le 2+2/(1-e^{-1})$. Lemma~\ref{lem:strip-growth} gives the exponent $2/d$.

For $u=1-1/N$ let $K=(u^{|i-j|})_{i,j}$, with diagonal one. For $N\ge2$, $(1-u^2)K^{-1}$ has diagonal $(1,1+u^2,\ldots,1+u^2,1)$ and off-diagonals $-u$ next to the diagonal, with other entries zero, as direct multiplication shows. This inverse is positive definite by strict diagonal dominance. Hence $\one^{\mathsf T}K^{-1}\one=[N(1-u)+2u]/(1+u)\le2$. By Cauchy--Schwarz in the $K$ norm, also trivially for $N=1$,
\begin{equation}\label{eq:geometric-kernel-comparison}
 \one\one^{\mathsf T}\preceq 2\bigl(u^{|i-j|}\bigr)_{i,j=1}^N,\qquad u=1-1/N .
\end{equation}
Pairing with the Gram matrix of the $x_i$ yields $\norm{\sum_i x_i}^2\le2E\Real P(u)\le C_d E N^{2/d}$. Split arbitrary complex coefficients into the positive and negative parts of their real and imaginary components. The triangle inequality and Cauchy--Schwarz cost a factor at most four, giving the upper bound for every Rayleigh quotient.

For the lower bound let $C_{ij}=k(2(i-j))$ from Proposition~\ref{prop:common-kernel}. This Gram matrix has diagonal one, and \eqref{eq:kenv} gives the directed inequality as well as $\Real C_{ij}\ge c_d(3N)^{-(1-2/d)}$. Testing against $\one/\sqrt N$ proves the lower bound.
\end{proof}

\section{Subcritical Tightness and Uniqueness}\label{app:matching}
Assume the subcritical hypotheses of Theorem~\ref{th:sharp-boundary}. Constants may depend on $x,L$ and the strict gap in \eqref{eq:subcritical-tightness}. We transfer layer counts to the empirical direction, then reduce uniqueness to \eqref{eq:uniform-residual} via Proposition~\ref{prop:matching-budget}.

\subsection{The Empirical Direction and Block Probabilities}\label{app:direction-transfer}
Set $r=\dim V=L-1$, $q=r-1$. Use $U,v_\sigma$ from Lemma~\ref{lem:pop-direction} and $H_n$ from Section~\ref{sec:sample-sandwich}. Choose a maximizing configuration $s$ by a fixed ordering and let $W_i=R_{s_i}Y_i$, $D_n=\sqrt{\Dv}$, $\widehat v=D_n^{-1}\sum_iW_i$. The unshifted sum is nondegenerate Gaussian, so $D_n>0$ almost surely. Then $D_n/n=D(\widehat\mu_n)=\max_v H_n(v)=H_n(\widehat v)$. Whenever possible, shift all $W_i$ to place $\widehat v$ in $U$. Disjoint translates make this choice measurable.

For fixed $v$, put $W(v)=W_v(Y)$ and $W_i(v)=W_v(Y_i)$. Write $\PP_v,\E_v$ for the product law of these folded rows and its expectation. For fixed $C_0>\norm x$, define the direction window and the event
\[
 \Omega_K=\{v\in U:\norm{v-v_\sigma}\le K\sigma/\sqrt n\},\qquad
 \mathcal A_K=\{\widehat v\in\Omega_K,\ D_n\le C_0n\}.
\]

\begin{lemma}\label{lem:direction-concentration}
For $U$ sufficiently small, there exist $c,c',C,\sigma_0,a>0$ and $K_0\ge1$ depending only on $x,L,C_0$ such that, for $0<\sigma\le\sigma_0$, $n\ge2$, $K\ge K_0$, and $K\sigma/\sqrt n\le a$,
\begin{equation}\label{eq:direction-concentration}
 \PP(\mathcal A_K^c)\le C e^{-cK^2}+C e^{-c'n/\sigma^2}.
\end{equation}
\end{lemma}

\begin{proof}
We compare the quadratic loss in Lemma~\ref{lem:pop-direction} with the centered empirical fluctuations in $U$.

Put $f_v(y)=h_v(y)-\ip x v$ for $v\in U$. Inside the ball $B(x,\eta)$ of Lemma~\ref{lem:pop-direction} the label is fixed, and outside it $\norm{x}\le C\sigma\norm{Z_1}$. For $u,v\in U$ this gives $|f_v(Y)-f_u(Y)|\le C\sigma\norm{Z_1}\,\norm{v-u}$. The squared Gaussian norm has a finite exponential moment. Symmetrization with an independent copy gives centered empirical increments of sub-Gaussian scale $C\sigma\norm{v-u}/\sqrt n$. Indeed, the $2k$-th moment of the symmetrized increment for one observation is bounded by $k!(C\sigma^2\norm{v-u}^2)^k$, and expansion of the exponential followed by independence gives the claim. Write $\mathcal Z=H_n-H_\sigma$ and $T_b=\{v\in U:\norm{v-v_\sigma}\le b\}$.

Starting from $\{v_\sigma\}$, join each point of a $b2^{-j}$-net of $T_b$ to a nearest point of the preceding net. By the covering bound in a bounded $q$-dimensional chart, level $j\ge1$ takes at most $C2^{jq}$ links of length at most $2b2^{-j}$. For $u\ge0$, the increment bound and a union bound give probability at most $Ce^{-j-cu^2}$ that any such increment exceeds $C_{\rm link}(\sigma b/\sqrt n)2^{-j}(\sqrt{j+1}+u)$ in absolute value, for fixed sufficiently large $C_{\rm link}$. Summing the thresholds along each chain and using continuity bounds $\sup_{v\in T_b}|\mathcal Z(v)-\mathcal Z(v_\sigma)|$ by $C(\sigma b/\sqrt n)(1+u)$ except with probability $Ce^{-cu^2}$.

On the annulus $b_k\le\norm{v-v_\sigma}\le2b_k$ in $U$, with $b_k=2^kK\sigma/\sqrt n$, the population loss is at least $\lambda b_k^2$ for some fixed $\lambda>0$. Take $b=2b_k$ and $u=\delta 2^kK$, choosing $\delta>0$ small and $K_0$ large so that $2C(K_0^{-1}+\delta)<\lambda$. An empirical maximizer in the annulus forces a threshold exceedance. Since $4^k\ge k+1$ and $K\ge1$, the probability of a maximizer in any of these annuli is at most $C\sum_{k\ge0}e^{-c4^kK^2}\le C'e^{-cK^2}$.

Outside the translates of the local neighborhood the noiseless objective lies a fixed positive distance below its maximum. Also $\sup_v|H_n(v)-h_v(x)|\le\sigma n^{-1}\sum_i\norm{Z_i}$. For fixed $b>0$, the right-hand side can exceed $b$ only if $\sum_i\norm{Z_i}^2\ge nb^2/\sigma^2$. Independence and $\E e^{\norm{Z_i}^2/4}=2^{r/2}$ bound this probability by $2^{nr/2}e^{-nb^2/(4\sigma^2)}$. Taking $b$ smaller than both half the noiseless gap and $C_0-\norm x$ controls the probability that the orbit misses the neighborhood or that $D_n>C_0n$. Adding the annular bound proves \eqref{eq:direction-concentration}.
\end{proof}

For the transfer to the empirical direction we need a density bound for the sum of the components orthogonal to a fixed direction.
\begin{lemma}\label{lem:tangent-density}
For $v\in U$, let $Q_v:\R^q\to V\cap v^\perp$ be a smoothly chosen orthonormal frame. There exist $\sigma_0,C>0$, depending only on $x,L,U$, such that for every $0<\sigma\le\sigma_0$, integer $N\ge1$, and fixed $v\in U$, the tangential sum $\sum_{i=1}^N Q_v^{\mathsf T}W_i(v)$ of independent folded rows has a density $f_{N,\sigma,v}$ on $\R^q$ satisfying
\begin{equation}\label{eq:tangent-density}
 \sup_{v\in U}\norm{f_{N,\sigma,v}}_\infty\le C(\sigma\sqrt N)^{-q}.
\end{equation}
\end{lemma}

\begin{proof}
Let $C_v$ be the alignment cone obtained by replacing $x$ by $v$ in $C_x$. Write $\varphi_\sigma$ for the density of $N(0,\sigma^2 I_V)$. The folded density is $p_{\sigma,v}(w)=\one_{C_v}(w)\sum_s\varphi_\sigma(R_{-s} w-x)$. It integrates to one because the winning cells partition the original sample space. Set $\zeta=(Q_v^{\mathsf T}W_1(v)-Q_v^{\mathsf T}x)/\sigma$. Under the common Gaussian coupling, $\zeta=Q_v^{\mathsf T}Z_1$ except on a misfolding event of probability $Ce^{-c/\sigma^2}$. Even on that event $\norm \zeta\le C\norm{Z_1}$. Thus the law of $\zeta$ approaches the standard Gaussian in total variation uniformly, has uniformly bounded third moment, and has uniformly positive covariance. Integration in the longitudinal variable bounds its density by $L(2\pi)^{-q/2}$.

Let $\Psi$ be the characteristic function of $\zeta$. Taylor expansion with a third order remainder, applied to an independent difference, gives $|\Psi(t)|\le e^{-c\norm t^2}$ on a fixed neighborhood of zero. Total variation gives a uniform bound $\rho<1$ off this neighborhood. Plancherel's identity and the density bound yield $\int|\Psi|^2\le C$, so $\int|\Psi|^N\le C N^{-q/2}+C\rho^{N-2}$ for $N\ge2$.  Since $\rho<1$, the right side is $O(N^{-q/2})$. Fourier inversion and restoration of the scale $\sigma$ give the required bound.

For $N\ge2$ the convolution of the first two $L^2$ densities is continuous and bounded, so we may take a version satisfying \eqref{eq:tangent-density} pointwise. For $N=1$ longitudinal integration gives a pointwise bounded version.
\end{proof}

Integrating over directions transfers estimates for independent foldings to the empirical maximizer.
\begin{lemma}\label{lem:block-transfer}
Fix $I\subset\{1,\ldots,n\}$ before observing the sample and set $m_I=|I|<n$. Assume the hypotheses of Lemma~\ref{lem:direction-concentration}. For every nonnegative measurable function $f:U\times V^{m_I}\to[0,\infty]$,
\begin{equation}\label{eq:block-transfer}
 \E\!\left[\one_{\mathcal A_K} f(\widehat v,W_I)\right]
 \le C K^q\Big(\frac{n}{n-m_I}\Big)^{q/2}
       \sup_{v\in\Omega_K}\E_v f(v,W_I(v)).
\end{equation}
Here $W_I=(W_i)_{i\in I}$, $W_I(v)=(W_i(v))_{i\in I}$, and the left side is an integral over $\mathcal A_K$. The constant $C$ depends only on $x,L,C_0,U$. In particular, $n/(n-m_I)\le3$ for both predetermined blocks of sizes $\lfloor n/2\rfloor,\lceil n/2\rceil$ when $n\ge2$.
\end{lemma}

\begin{proof}
Changing row $i$ alone gives $\|D_n\widehat v-(I-R_h)W_i\|^2\le D_n^2$. Thus, almost surely for every $i$ and $h\ne0$,
\begin{equation}\label{eq:one-row-change}
 2D_n\ip{\widehat v}{(I-R_h)W_i}\ge\norm{(I-R_h)W_i}^2>0 .
\end{equation}
The exceptional rows belong to a finite union of proper fixed subspaces of shifts, each Gaussian-null. In particular each selected row is in the interior of $C_{\widehat v}$.

Relabel the indices so that $n\notin I$. Decompose the integral over $\mathcal A_K$ by the selected label vector $s$, including the common shift placing $\widehat v$ in $U$. The fixed tie rule and the disjoint translates of $U$ count each sample in $\mathcal A_K$ once. For fixed $s$, the change $w_i=R_{s_i}y_i$ preserves volume and gives the density $\prod_i\varphi_\sigma(R_{-s_i}w_i-x)$. Next replace $(w_1,\ldots,w_n)$ by $(w_1,\ldots,w_{n-1},m)$ with $m=\sum_iw_i$. This change has absolute determinant one. In $r=\dim V$, polar coordinates $m=\varrho v$ give $dm=\varrho^q\,d\varrho\,d\omega(v)$, where $q=r-1$ and $\omega$ is spherical surface measure. The integration radius $\varrho$ equals $D_n$ on the selected configuration. With $v$ fixed, write $w_i=a_i v+Q_v b_i$ in the orthonormal frame of Lemma~\ref{lem:tangent-density}. Then
\[
 a_n=\varrho-\sum_{i<n}a_i,\qquad b_n=-\sum_{i<n}b_i .
\]
The volume element for the first $n-1$ rows is $\prod_{i<n}(da_i\,db_i)$, and $d\varrho=da_n$ at fixed $a_1,\ldots,a_{n-1}$. The smooth frame and finite cone inequalities ensure joint measurability, so Tonelli's theorem applies.

Since $f\ge0$, replacing selection of $s$ by the necessary constraints $w_i\in C_v$, $v\in\Omega_K$ and $0<\varrho\le C_0n$ gives an upper bound. Bound $\varrho^q$ by $(C_0n)^q$, extend the $a_n$ integral to $\R$, and sum over all $s$. The label sum factors as $\prod_i p_{\sigma,v}(w_i)$, with the folding indicator included in each density. Thus
\[
 \E[\one_{\mathcal A_K}f(\widehat v,W_I)]
 \le (C_0n)^q\int_{\Omega_K}\int
 f(v,w_I)\prod_{i=1}^n p_{\sigma,v}(a_i v+Q_v b_i)
 \,\prod_i da_i\prod_{i<n}db_i\,d\omega(v).
\]
To integrate the complement of $I$, first integrate its longitudinal coordinates. Each gives the density of a tangential component as in Lemma~\ref{lem:tangent-density}. Integration over the $n-m_I-1$ free complementary tangent coordinates gives their convolution with the last density, evaluated at $-\sum_{i\in I}b_i$. The resulting inner integral is
\[
 \int f(v,w_I)\,
 f_{n-m_I,\sigma,v}\!\left(-\sum_{i\in I}b_i\right)
 \prod_{i\in I}\bigl[p_{\sigma,v}(w_i)\,da_i\,db_i\bigr] .
\]
Use the pointwise versions in Lemma~\ref{lem:tangent-density}, including when the complement has just one row. Its bound $C(\sigma\sqrt{n-m_I})^{-q}$, the area estimate $\omega(\Omega_K)\le C(K\sigma/\sqrt n)^q$, and the product law of the $m_I$ rows at fixed $v$ prove \eqref{eq:block-transfer}.
\end{proof}

\subsection{Orbit Normals and Gaussian Boundary Estimates}\label{app:boundary-geometry}

Let $V_x=\Span\{R_hx:h\in G\}$. Reflection $2P_{V_x}-I$ commutes with the shifts, fixes $x$, and preserves the noise law. The spherical ball $U$ about $v_0$ is invariant under this reflection. Local uniqueness of the population maximizer gives
\begin{equation}\label{eq:orbit-span}v_\sigma\in V_x.\end{equation}
Every Fourier coefficient of $v_0$ on the support of $V_x$ is nonzero, and the corresponding coefficients of $v_\sigma$ converge to them. Multiply by their ratios on this support and act by the identity on $V_x^\perp$. Conjugate symmetry gives an invertible real operator $P_\sigma$ with
\begin{equation}\label{eq:frequency-transport}
 P_\sigma v_0=v_\sigma,\qquad P_\sigma R_h=R_hP_\sigma,\qquad P_\sigma\to I .
\end{equation}
Write $n_h(v)=(I-R_{-h})v$, $t_h(v,w)=\ip{n_h(v)}{w}$, and $D_h(v)=t_h(v,v)$. On $U$ all $D_h$ for $h\ne0$ have a common positive lower bound. For $0\ne w\in C_v$, set
\begin{equation}\label{eq:directional-margins}
 d_h(v,w)=\frac{t_h(v,w)}{D_h(v)\norm w},\qquad
 \ell(v,w)=\norm w\,d_{(1)}(v,w) .
\end{equation}
Here $d_{(1)}\le d_{(2)}$ are the two smallest margins, counted over distinct nonzero shifts. Thus $\ell(v,w)=\min_{h\ne0}t_h(v,w)/D_h(v)$ supplies a common baseline, so $t_h(v,w)-\ell(v,w)D_h(v)\ge0$ for every $h\ne0$. The full-dimensional polyhedral cone is defined by its facets. Separation of a finitely generated cone therefore gives, for every redundant shift $g\notin\mathcal G_x$, $g\ne0$,
\begin{equation}\label{eq:redundant-normal}
 n_g(v_0)=\sum_{h\in\mathcal G_x}\lambda_{gh}n_h(v_0),
 \qquad \lambda_{gh}\ge0,\quad \sum_h\lambda_{gh}>0 .
\end{equation}
By \eqref{eq:frequency-transport} the same coefficients work exactly at $v_\sigma$. Taking inner products and normalizing as in \eqref{eq:directional-margins} gives throughout $\Omega_K$
\begin{equation}\label{eq:redundant-stability}
 d_g(v,w)\ge\sum_{h\in\mathcal G_x}\frac{\lambda_{gh}D_h(v)}{D_g(v)}d_h(v,w)
             -CK\sigma/\sqrt n .
\end{equation}
The sums of coefficients have a uniform positive lower bound whenever redundant shifts exist. Choose $0<\kappa<1/8$ smaller than half that bound. If a redundant $g$ is the unique minimizer and $d_{(1)}<\kappa d_{(2)}$, every facet margin is at least $d_{(2)}$. Hence
\begin{equation}\label{eq:redundant-cutoff}d_{(2)}\le b_n,\qquad b_n=C_K\sigma/\sqrt n .\end{equation}

Put $\delta_n=\sigma^2$ and fix small $\eta_0>0$. Zero margins are Gaussian-null at fixed $v$ and excluded at $\widehat v$ by \eqref{eq:one-row-change}. The central region is $d_{(1)}>\delta_n$. Within $0<d_{(1)}\le\delta_n$, the balanced region has $d_{(1)}\ge\kappa d_{(2)}$. Otherwise the minimizer $g$ is unique, and we partition by the second margin as follows.
\begin{equation}\label{eq:single-facet-layers}
 \begin{aligned}
 \mathcal P_g&=\{d_g=d_{(1)},\ 0<d_{(1)}\le\delta_n,\ d_{(1)}<\kappa d_{(2)}\},\\
 \mathcal P_{g,\mathrm{out}}&=\mathcal P_g\cap\{d_{(2)}>\eta_0\},\\
 \mathcal P_{gj}&=\mathcal P_g\cap\{a_j/2<d_{(2)}\le a_j\},\qquad
 a_j=\eta_0 2^{-j},\quad j=0,1,\ldots .
 \end{aligned}
\end{equation}
We use the same sets on the unit sphere and for their radial extensions in the alignment cone. For an empirical sample they also denote the corresponding row indices. At fixed $K$, \eqref{eq:redundant-cutoff} excludes an outer layer for a redundant shift once $n$ is large and restricts its inner layers to $a_j<2b_n$.

Let $\omega$ denote surface measure on the unit sphere. At $v_0$ the normals for distinct nonzero shifts are nonparallel because three distinct equal-norm orbit points cannot be collinear. Shrink $U$ so that their angles stay uniformly away from $0,\pi$. Where two margins are small, the projections of their normals onto the tangent space remain linearly independent, with Gram determinant uniformly bounded below. A local change of variables in these two coordinates, on finitely many charts by compactness, gives bounded area density. If $r=2$, two nonparallel normals have no common orthogonal unit vector and the near-intersection is empty for sufficiently small margins. Summing over the possible shifts giving the second margin yields
\begin{align}
 \omega\{\omega'\in\mathcal P_{gj}:d_g(v,\omega')\le t\}
   &\le C a_jt,\qquad 0<t\le\kappa a_j ,\label{eq:two-margin-area}\\
 \int_{\{0<d_{(1)}\le\delta,\ d_{(2)}\le d_{(1)}/\kappa\}}
            \frac{d\omega}{d_{(1)}}&\le C\delta,\qquad 0<\delta\le\delta_0 .\label{eq:balanced-area}
\end{align}

The second bound integrates $\int_0^\delta\int_0^{u/\kappa}u^{-1}\,dz\,du$. The outer layer needs only the area estimate $Ct$ for one band.

Choose $c_0>0$ strictly between the upper limit in \eqref{eq:subcritical-tightness} and $A(x)$. For a facet of order $d=\ord(g)\ge3$, take $\gamma_g>\tan(\pi/d)$ sufficiently close to the endpoint and put $\alpha_g=2\arctan(\gamma_g)/\pi$. For order two put $\alpha_g=1$. We can then arrange
\begin{align}
 \alpha_gc_0&<c_g<B_g,\label{eq:facet-slack-scale}\\
 \rho_g&=\sigma^{-r}e^{-c_g/\sigma^2},\qquad
 J_g=(1+\log n)^{\alpha_g},\qquad \xi_g=\sqrt{\rho_g/J_g}.\label{eq:facet-scales}
\end{align}
The strict gap gives $\rho_gJ_g\to0$ and $\xi_gJ_g\to0$. In the fixed-direction folded region where $g$ minimizes the margin and $d_g\le\delta_n$,
\begin{equation}\label{eq:folded-boundary-density}p_{\sigma,v}(w)\le C\rho_g e^{-c\norm w^2},\qquad v\in\Omega_K .\end{equation}
Set $\Phi(w)=\tfrac12\min_{s\in G}\norm{w-R_sx}^2$. The folded density is at most $C\sigma^{-r}e^{-\Phi(w)/\sigma^2}$, and $\Phi(w)=\norm{w-x}^2/2$ on $C_x$. Choose $R>2\norm{x}$ with $R^2/16>\max_{g\in\mathcal G_x}c_g$. For fixed $K$, $\sup_{v\in\Omega_K}\norm{v-v_0}\to0$. On $\norm w\le R$, the cone inequalities and $0\le t_g(v,w)\le D_g(v)R\sigma^2$ put every limit point of $w$ in $F_g$. Compactness and $\inf_{F_g}\Phi=B_g$ give $\Phi(w)\ge(B_g+c_g)/2\ge c_g+\sigma^2 R^2/16$ there for all large $n$, uniformly over the finitely many actual facets. Outside the ball, $\Phi(w)\ge\norm w^2/8\ge c_g+\norm w^2/16$. For $\sigma\le1$ both estimates give \eqref{eq:folded-boundary-density} with $c=1/16$, leaving an integrable radial factor even after multiplication by $e^{\norm w}$. Since $\bigcup_{h\ne0} F_h$ is closed and avoids $x$, the same argument gives a common positive cost $c_*$ on the full boundary band, including the balanced region. For redundant shifts $\sigma^{-r}e^{-c_*/\sigma^2}$ stays bounded, giving \eqref{eq:folded-boundary-density} with $1$ in place of $\rho_g$.

\subsection{Uniform Layer Counts at the Empirical Optimum}\label{app:layer-counts}
Fix $K$ and $v\in\Omega_K$. First consider an inner layer of an actual facet $g$. Write $B_t=\{w\in\mathcal P_{gj}:d_g(v,w)\le t\}$. Integrate \eqref{eq:folded-boundary-density} radially with weights $1$ and $e^{\norm{w}}-1$, respectively, and use \eqref{eq:two-margin-area} to obtain
\begin{equation}\label{eq:thin-layer-mgf}
 \PP_v\{W(v)\in B_t\}\le C\rho_ga_jt,\qquad
 \E_v e^{\norm{W(v)}\one_{B_t}(W(v))}\le \exp(C\rho_ga_jt).
\end{equation}
The single-band area bound gives the same inequalities on an actual outer layer with $a_{\mathrm{out}}=1$. On inner layers of a redundant shift use \eqref{eq:thin-layer-mgf} with $1$ in place of $\rho_g$. Set $t_*=\min(\delta_n,\kappa a_j)$ on inner layers and $t_*=\delta_n$ on outer layers. For either type of actual facet layer set
\begin{equation}\label{eq:count-scales}
 H_{gj}=n\xi_g\sqrt{a_j},\qquad
 \theta_{gj}=\frac{n\rho_ga_j}{H_{gj}}=(\rho_g J_g)^{1/2}\sqrt{a_j}.
\end{equation}
For a redundant shift take $H_{gj}=n\sqrt{a_j}$ and $\theta_{gj}=\sqrt{a_j}$. On a predetermined half-sample $I$, define the cumulative mass and the failure event for this layer by
\[
 M_I(t)=\sum_{\substack{i\in I\\ W_i(v)\in B_t}}\norm{W_i(v)},\qquad
 F_{gj,I}(v)=\{\exists\,0<t\le t_*:\ M_I(t)>H_{gj}t/2\}.
\]
It suffices to test the observed margins in the layer, so the event is measurable.

To bound the failure probability on one layer, abbreviate $H=H_{gj}$, $\theta=\theta_{gj}$, and $u=\theta^{-1/2}$. Failure for $t\le\min(t_*,2u/H)$ requires at least one row in that thin layer. Equation~\eqref{eq:thin-layer-mgf} and a union bound give probability at most $C\theta u=C\sqrt\theta$. Cover the rest by intervals starting at $t_k=2^k(2u/H)$, $k\ge0$. Failure in $[t_k,\min(2t_k,t_*)]$ forces the mass at its right endpoint to exceed $Ht_k/2$. The rows are independent at a fixed direction, so exponential Markov and \eqref{eq:thin-layer-mgf} bound the probability by $\exp(-Ht_k/2+2C\theta Ht_k)$. By \eqref{eq:facet-scales} and the restriction on redundant layers, $\theta\to0$ uniformly over the layers in question. Hence
\begin{equation}\label{eq:one-layer-failure}
 \sup_{v\in\Omega_K}\PP_v(F_{gj,I}(v))
 \le C\sqrt\theta+\sum_{k\ge0}e^{-c\,2^k/\sqrt\theta}
 \le C'\sqrt\theta .
\end{equation}
The last bound uses $e^{-c z}\le C_c/z$ and $\sum_{k\ge0}2^{-k}=2$. If the first threshold exceeds $t_*$, only the first term is needed.

We sum the failure probabilities before transferring the counts. Take $F_I(v)=\bigcup_{g,j} F_{gj,I}(v)$, including each actual outer layer. Equation~\eqref{eq:one-layer-failure} already covers all thresholds on one layer. Since $\sum_{j\ge0}a_j^{1/4}<\infty$ and $\sum_{a_j<2b_n}a_j^{1/4}\le C b_n^{1/4}$, the fixed-direction union satisfies
\begin{equation}\label{eq:all-layer-failure}
 \sup_{v\in\Omega_K}\PP_v(F_I(v))\le
 C\left[\sum_{g\in\mathcal G_x}(\rho_gJ_g)^{1/4}+b_n^{1/4}\right]
 =:\eta_{n,K}\longrightarrow0 \qquad(n\to\infty).
\end{equation}
For each predetermined half-sample, apply Lemma~\ref{lem:block-transfer} once to the indicator of the union $F_I(v)$, before any SDP-dependent choice of rows or weights. If both blocks succeed, their bounds $H_{gj}t/2$ add to $H_{gj}t$. At the empirical direction, the probability of any full-sample layer or threshold failing is at most $\PP(\mathcal A_K^c)+2CK^q3^{q/2}\eta_{n,K}$. Use Lemma~\ref{lem:direction-concentration}, first letting $n\to\infty$ and then $K\to\infty$. Thus with probability tending to one, simultaneously at $\widehat v$,
\begin{equation}\label{eq:layer-count}
 \sum_{\substack{i\in\mathcal P_{gj}\\d_g(\widehat v,W_i)\le t}}\norm{W_i}
     \le H_{gj}t,\qquad 0<t\le t_* .
\end{equation}
At fixed $K$ the excluded redundant layers are empty on $\mathcal A_K$, so \eqref{eq:layer-count} covers every occupied inner and outer layer.

To handle later choices of rows, observe that for any finite family of nonnegative margins $d_i$ and masses $m_i$ with $\sum_{j:d_j\le d_i}m_j\le H d_i$, all $0\le b_i\le m_i$ satisfy
\[
 \left(\sum_i b_i\right)^2
 \le 2\sum_i b_i\sum_{j:d_j\le d_i}m_j\le 2H\sum_i b_i d_i .
\]
Ordering each pair by its larger margin gives the first inequality. Put $\ell_i=\ell(\widehat v,W_i)$. On the event in \eqref{eq:layer-count}, for every inner layer and every subset $I$ of its row indices,
\begin{equation}\label{eq:layer-subsets}
 \left(\sum_{i\in I}\norm{W_i}\right)^2\le 2H_{gj}\sum_{i\in I}\ell_i,\qquad
 \sum_{i\in\mathcal P_{gj}}\norm{W_i}\le H_{gj}t_*\le\kappa H_{gj}a_j .
\end{equation}
The first inequality also holds on an outer layer, whose total mass is at most $H_{g,\mathrm{out}}\delta_n$.

\subsection{Gram Energy and Uniqueness}\label{app:gram-energy}
In folded coordinates the discrete optimum has identity blocks and $m=\sum_iW_i=D_n v$ with $v=\widehat v$. The total baseline $T=\sum_i\ell_i$ gives the weights $\lambda_i=\ell_i/T$ and the ratio $R=T/D_n$.

The quantities $D_n/n$, $T/n$ and $n^{-1}\sum_i\norm{W_i}$ all converge in probability to $\norm x$. For the first and third, the errors are at most $\sigma n^{-1}\sum_i\norm{Z_i}$. For the second, on $v\in U$ we have $W_i=Y_i$ inside $B(x,\eta)$ and $\norm{W_i-x}\le2\norm x+\sigma\norm{Z_i}\le C\sigma\norm{Z_i}$ outside. The minimum $\ell(v,w)$ of the finitely many forms $t_h(v,w)/D_h(v)$ is uniformly Lipschitz in $w$ on $U$. Now $v\to_p v_0$ and $\ell(v_0,x)=\norm x$ give the limit for $T/n$, hence $R\to_p1$.

For any $X\in\mathcal F_{L,n}$ take an isometric Gram representation $X_{ij}=U_i^*U_j$. Set $\bar U=\sum_i\lambda_i U_i$ and $B_i=\bar U^*U_i=\sum_h p_i(h)R_h$. The edge convention in Section~\ref{sec:setting} gives $p_i(h)=\sum_j\lambda_j p_{ji}(-h)$, so $p_i$ is a probability vector. Define
\[
 \widetilde V_i=(U_i-\bar U,(I-\bar U^*\bar U)^{1/2}),\quad
 e_i=W_i-(D_n/T)\ell_i v,\quad z=\sum_i U_iW_i ,
\]
\[
 E=D_n^2-\norm{\bar Um}^2,\qquad
 \mathcal E_{\mathrm{slack}}=D_n\sum_{i,h}p_i(h)\bigl(t_h(v,W_i)-\ell_i D_h(v)\bigr)\ge0.
\]

Here $E$ measures the loss of squared norm from $m$ to $\bar U m$, and $\mathcal E_{\mathrm{slack}}$ is the weighted sum of the excess margins above the baseline. Set $D_0=t_0(v,w)=0$ and write $u=\bar U m$. Since $\sum_i e_i=0$, we have $\sum_i\widetilde V_i e_i=(z-u,0)$. Using $\sum_i\lambda_iB_i=\bar U^*\bar U$ gives
\[
 D_n\sum_{i,h}p_i(h)\ell_i D_h(v)=RE,\quad
 \ip{u}{z}=D_n^2-D_n\sum_{i,h}p_i(h)t_h(v,W_i)=D_n^2-RE-\mathcal E_{\mathrm{slack}} .
\]
Substituting in $\norm z^2=\norm{z-u}^2+2\ip uz-\norm u^2$ gives the identity
\begin{equation}\label{eq:gram-loss}
 D_n^2-\norm z^2=(2R-1)E+2\mathcal E_{\mathrm{slack}}-\Big\|\sum_i\widetilde V_i e_i\Big\|^2 .
\end{equation}
Since $\widetilde V_i^*\widetilde V_i=2I-B_i-B_i^*$, we have $\norm{\widetilde V_i y}^2=\sum_h p_i(h)\norm{(I-R_h)y}^2$. For $v\in U$, $\min_{h\ne0}\norm{(I-R_h)v}$ is bounded below. This and $\sum_i\lambda_i B_i=\bar U^*\bar U$ give
\begin{equation}\label{eq:augmented-energy}
 \norm{\widetilde V_i}_{\rm op}^2\le C\norm{\widetilde V_i v}^2,\qquad
 \sum_i\ell_i\norm{\widetilde V_i v}^2=2TE/D_n^2 .
\end{equation}

On the data event $v\in U$, $cn\le D_n,T\le Cn$ and $\sum_i\norm{W_i}\le Cn$, the last expression is at most $C'E/n$ for every feasible matrix. By the preceding limits this event has probability tending to one for suitable fixed $c,C>0$.

A uniform residual estimate now suffices for uniqueness.
\begin{prop}\label{prop:matching-budget}
For any folded sample assume $D_n>0$, $v$ is aperiodic, and every $\ell_i>0$. If some $0\le\varepsilon\le2$ satisfies $\varepsilon<2T/D_n-1$ and $\norm{z-\bar U m}^2\le\varepsilon(E+\mathcal E_{\mathrm{slack}})$ for every feasible matrix, then the relative matrix of the folding is the unique relaxed optimum.
\end{prop}
\begin{proof}
Since $\bar U$ is a convex combination of isometries, $E\ge0$. The definition of $\ell_i$ gives $\mathcal E_{\mathrm{slack}}\ge0$. The objective identity \eqref{eq:gram-loss} yields
\begin{equation}\label{eq:uniform-energy-loss}
 D_n^2-\norm z^2\ge(2R-1-\varepsilon)E+(2-\varepsilon)\mathcal E_{\mathrm{slack}} .
\end{equation}
The folded configuration attains $D_n^2$. Equality for any competing matrix forces $E=0$ because its coefficient is strictly positive. By \eqref{eq:augmented-energy} and $\ell_i>0$, $\widetilde V_i v=0$ for every row. Since $\norm{\widetilde V_i v}^2=\sum_h p_i(h)\norm{(I-R_h)v}^2$, aperiodicity gives $p_i(0)=1$. Thus $B_i=I_L$ and $\bar U^*\bar U=\sum_i\lambda_i B_i=I_L$, so $\widetilde V_i^*\widetilde V_i=2I_L-B_i-B_i^*=0$. All $U_i$ equal $\bar U$, and every $X_{ij}=I_L$. Undoing the folding gives uniqueness. The same argument shows that whenever $E=0$ the residual vanishes.
\end{proof}

\subsection{Spectral Bounds with Slack}\label{app:frequency-bins}
On a layer with one closest competitor, slack from the other shifts limits correlations between Gram vectors of different radii.

In the complexification use $f_k(a)=L^{-1/2}e^{2\pi ika/L}$, so $R_h f_k=\chi_k(h)f_k$ with $\chi_k(h)=e^{-2\pi ikh/L}$. Inner products are conjugate-linear in their first entry. For a facet $g$ of order $d=\ord(g)\ge3$ there exist fixed weights $q_k>0$ for every $1\le k<L$ such that
\[
 F_g^\circ(h)=\sum_{k=1}^{L-1}q_k
       (1-\Real\chi_k(h)-\gamma_g\Imag\chi_k(h))\ge0,\qquad
 F_g^\circ(h)=0\ \Longleftrightarrow\ h\in\{0,g\}.
\]
Choose $k_0$ with $\chi_{k_0}(g)=e^{2\pi i/d}$ and denote the corresponding parenthesis by $b(h)$. At $\gamma_g=\tan(\pi/d)$ the supporting line of the regular $d$-gon meets the subgroup $\langle g\rangle$ at just $0,g$. Increasing $\gamma_g$ slightly gives $b(g)<0$. Give weight one to $k_0$ and weight $-b(g)/(L-b(g))$ to the other nonzero frequencies. The sum of all parentheses at a nonzero $h$ is $L$, so this cancels the value at $g$. Adding the same sufficiently large weight to the nontrivial characters in the annihilator of the subgroup adds zero on the subgroup and a positive constant off it. Finiteness preserves strict positivity at the remaining subgroup points.

Write $T_{ij}^{(k)}=\ip{U_i f_k}{U_j f_k}$, $b_i^{(k)}=\ip{\bar U f_k}{U_i f_k}$, and $F_{ij}^{(k)}=1+T_{ij}^{(k)}-\overline{b_i^{(k)}}-b_j^{(k)}$. This is the Gram matrix of the augmented vectors $\widetilde V_i f_k$. Let $z_i^{(g)}=\bigoplus_{k\ne0}\sqrt{q_k}\widetilde V_i f_k$, $K_{ij}^{(g)}=\ip{z_i^{(g)}}{z_j^{(g)}}$, $r_i^2=K_{ii}^{(g)}$, and $\tau_i=2\sum_h p_i(h)F_g^\circ(h)$. Edgewise nonnegativity and $F_g^\circ(-h)\ge0$ give $\sum_k q_k(\Real T^{(k)}_{ij}-\gamma_g\Imag T^{(k)}_{ij})\le\sum_k q_k$. Substitution in the augmented Gram matrix, using $\tau_i=r_i^2-2\gamma_g\sum_kq_k\Imag b_i^{(k)}$, yields
\begin{equation}\label{eq:node-slack}
 \Real K_{ij}^{(g)}-\gamma_g\Imag K_{ij}^{(g)}
 \le r_j^2+(\tau_i-\tau_j)/2 .
\end{equation}

If $\ord(g)=2$ or $g$ is redundant, take $q_k=1$, $\tau_i=0$ and use only positive semidefiniteness. On each occupied layer $\mathcal P_{gj}$, including the outer layer, define
\begin{equation}\label{eq:local-energies}
 E_{gj}=n\sum_{i\in\mathcal P_{gj}}\ell_i r_i^2,\qquad
 \mathcal E_{\mathrm{slack},gj}=D_n\sum_{i\in\mathcal P_{gj},h}p_i(h)
       \bigl(t_h(v,W_i)-\ell_iD_h(v)\bigr).
\end{equation}

Equation~\eqref{eq:augmented-energy}, the fixed weights, and disjointness of the layers give $\sum_{g,j}E_{gj}\le CE$ and $\sum_{g,j}\mathcal E_{\mathrm{slack},gj}\le\mathcal E_{\mathrm{slack}}$. On an inner layer of an actual facet with $\ord(g)\ge3$, each inactive shift $h\notin\{0,g\}$ satisfies $d_h-d_g\ge(1-\kappa)a_j/2$, and $t_h(v,W_i)-\ell_iD_h(v)=D_h(v)\norm{W_i}(d_h-d_g)$. Since $F_g^\circ$ is bounded and vanishes at $0,g$, all weights $0\le w_i\le C\norm{W_i}$ satisfy
\begin{equation}\label{eq:layer-slack}
 \sum_{i\in\mathcal P_{gj}}w_i \tau_i\le C\mathcal E_{\mathrm{slack},gj}/(na_j).
\end{equation}

The following estimate allows the bins and weights to depend on the data.
\begin{lemma}\label{lem:weighted-bins}
Let $z_i$ be a finite family of vectors in a complex Hilbert space, with inner product conjugate-linear in its first argument. Put $r_i=\norm{z_i}$, take $\tau_i\ge0$ and $\gamma>0$, and cover all nonzero radii by $N\ge1$ consecutive bins $[e^h r_*,e^{h+1}r_*)$, $0\le h<N$, $r_*>0$. Write $i\in h$ if the row belongs to bin $h$. Assume that for $i\in h$, $j\in l$, $h>l$,
\[
 \Real\ip{z_i}{z_j}-\gamma\Imag\ip{z_i}{z_j}
       \le r_j^2+(\tau_i-\tau_j)/2 .
\]
For any real weights $w_i\ge0$ put $M_h=\sum_{i\in h}w_i$ and $M_h\bar r_h^2=\sum_{i\in h}w_i r_i^2$. Set $\bar r_h=0$ on bins of zero mass. Write $E_0=\sum_h M_h^2\bar r_h^2$, $B_w=\sum_i w_i$, and $G_w=\sum_i w_i\tau_i$. There is a constant $C_\gamma$ depending only on $\gamma$ such that
\begin{equation}\label{eq:weighted-bin-bound}
 \left\|\sum_i w_i z_i\right\|^2
 \le C_\gamma N^{\,2\arctan(\gamma)/\pi}(E_0+B_wG_w).
\end{equation}
\end{lemma}
\begin{proof}
If $E_0=0$ all positively weighted vectors vanish. Otherwise set $u_h=\sum_{i\in h}w_i\overline{z_i}$ in the conjugate Hilbert space to reverse the sign of the imaginary part. Put $M_h\bar\tau_h=\sum_{i\in h}w_i\tau_i$, with $\bar\tau_h=0$ on bins of zero mass. Form $P$ as in \eqref{eq:ordered-polynomial} with vectors $u_h$ and normalization $E_0$.
The unit-circle identity following \eqref{eq:ordered-polynomial} gives $\Real P\ge0$ in the disk, and weighted Cauchy--Schwarz gives $0\le P(0)=\sum_h\norm{u_h}^2/E_0\le1$. For $h>l$, summing the directed constraint with weights $w_iw_j$ bounds $\Real\ip{u_h}{u_l}+\gamma\Imag\ip{u_h}{u_l}$ by $M_hM_l(\bar r_l^2+(\bar\tau_h-\bar\tau_l)/2)$. On positive-mass bins $\bar r_l/\bar r_h\le e^{1-(h-l)}$. At each separation $k=h-l$, Cauchy--Schwarz gives $\sum_{h-l=k}(M_h\bar r_h)(M_l\bar r_l)\le E_0$, so the radius terms sum to at most $CE_0$ by a geometric series. The positive slack contributions sum to at most $B_wG_w/2$. Hence $\Real F(t)+\gamma\Imag F(t)\le B=C+B_wG_w/E_0$ on $0\le t<1$, with $F=1+P$ and $C\ge2$. Lemma~\ref{lem:strip-growth} gives $|F(t)|\le C_\gamma B(1-t)^{-2\arctan(\gamma)/\pi}$.

Take $t=1-1/N$. The comparison $\one\one^{\mathsf T}\preceq2(t^{|h-l|})_{hl}$ from \eqref{eq:geometric-kernel-comparison} gives $\|\sum_h u_h\|^2\le2E_0\Real P(t)$. For $N=1$ use $\norm{u_0}^2\le E_0$ directly. Conjugation preserves norms for real weights, so restoring the normalization proves \eqref{eq:weighted-bin-bound}.
\end{proof}

\Needspace{7\baselineskip}
At very low noise we use a direct certificate.
\begin{lemma}\label{lem:orbit-ball}
If $\Delta=\min_{h\ne0}\norm{x-R_hx}>0$ and $\max_i\norm{y_i-x}\le\Delta/5$ after undoing the true shifts, then the true relative matrix is the unique optimum of the full SDP.
\end{lemma}
\begin{proof}
For $h\ne0$, the triangle inequality gives $\norm{y_i-y_j}\le2\Delta/5$ and $\norm{y_i-R_h y_j}\ge3\Delta/5$. Squaring and using the isometry of $R_h$ shows $\ip{y_i}{y_j}>\ip{y_i}{R_hy_j}$. Every feasible block averages these scores with nonnegative probabilities. Equality with the true objective therefore forces every edge to put all its mass on the identity, which determines the full matrix.
\end{proof}

Along indices with $\sigma<n^{-1/4}$, the Gaussian exponential moment and a union bound give
$\PP(\max_i\norm{Y_i-x}>u)\le n\,2^{r/2}\exp[-u^2/(4\sigma^2)]\to0$ for each $u>0$. By Lemma~\ref{lem:orbit-ball} the true relative matrix is uniquely optimal with probability tending to one. In the representative near $v_0$, all rows then have the identity label, $v\to_p v_0$ and their margins converge uniformly to $d_{(1)}(v_0,x)>0$. Thus all rows are central with probability tending to one. For the remaining layer estimates it suffices to consider sizes with $\sigma\ge n^{-1/4}$. For $h\ne0$, the rank of $I-R_h$ on $V$ is $L-\gcd(h,L)\ge2$. A Gaussian density bound on its image gives $\PP(\norm{(I-R_h)Y_i}\le n^{-2})\le C(n^{-2}/\sigma)^{L-\gcd(h,L)}$. The union bound over $i,h$ tends to zero. The norm is invariant under folding, so \eqref{eq:one-row-change} and $D_n\le C_0n$ yield $\min_i\ell_i\ge c n^{-5}$ with high probability.

Return to the sample and fix a shift $g$ on the common data event giving \eqref{eq:layer-count} and the preceding size bounds. For every feasible $X$ with $E>0$, take any sample weights $0\le w_i\le C_w\norm{W_i}$ with fixed $C_w$. The bins and weights may depend on $X$. By \eqref{eq:augmented-energy} and $\min_i\ell_i\ge c n^{-5}$ we have $r_i^2\le CEn^4$. Across all layers for this shift, first omit rows with $r_i<r_*=\sqrt E\,n^{-4}$. Since $\sum_i w_i\le C_w\sum_i\norm{W_i}\le Cn$, the squared norm of their total contribution is at most $CEn^{-6}$. This error is incurred only once per shift. The ratio of the remaining radii is at most $Cn^6$, so the number of bins in Lemma~\ref{lem:weighted-bins} satisfies $N\le C(1+\log n)$. On a fixed inner layer define $M_h,\bar r_h,E_0,B_w,G_w$ using $z_i=z_i^{(g)}$ and the retained rows of that layer. Nonzero radii within a bin differ by at most a factor of $e$. Apply \eqref{eq:layer-subsets} to bound the squared mass of each occupied bin, multiply by $\bar r_h^2$, and sum to obtain
\begin{equation}\label{eq:bin-energy}
 E_0=\sum_hM_h^2\bar r_h^2\le C(H_{gj}/n)E_{gj},\qquad
 B_w\le C H_{gj}a_j .
\end{equation}

\subsection{Uniform Residual Bounds}\label{app:uniform-residual}
Write $h_i=W_i-\ell_i v$, so $e_i-h_i=(1-D_n/T)\ell_i v$. We bound the contribution of $h_i$ on layers with one closest competitor by the common counts and node slack, at balanced intersections by the two-margin area bound, and in the center by concentration near $x$. Equation~\eqref{eq:augmented-energy} then controls the correction $e_i-h_i$.

On an inner layer of an actual facet $g$ with $\ord(g)\ge3$, apply Lemma~\ref{lem:weighted-bins} with $\gamma=\gamma_g$, $z_i=z_i^{(g)}$, and the directed bound \eqref{eq:node-slack}. Equations~\eqref{eq:layer-slack}, \eqref{eq:bin-energy}, and $N\le C(1+\log n)$ give, on the retained rows,
\begin{equation}\label{eq:facet-bin-residual}
 \Big\|\sum_{\substack{i\in\mathcal P_{gj}\\r_i\ge r_*}} w_i z_i^{(g)}\Big\|^2
 \le C\xi_gJ_g\sqrt{a_j}(E_{gj}+\mathcal E_{\mathrm{slack},gj}) .
\end{equation}

The $a_j$ in the bound for $B_w$ cancels the $1/a_j$ in the bound for $G_w$, leaving the coefficient $CJ_g H_{gj}/n$. The outer layer likewise satisfies $E_0\le C(H_{g,\mathrm{out}}/n)E_{g,\mathrm{out}}$. Its mass is at most $CH_{g,\mathrm{out}}\delta_n$. For inactive shifts, $d_h-d_g\ge(1-\kappa)\eta_0$, giving $G_w\le C\mathcal E_{\mathrm{slack},g,\mathrm{out}}/(n\eta_0)$. With $\delta_n\le\eta_0$ the outer coefficient is $C\xi_gJ_g$. If $\ord(g)=2$, use $\|\sum_h u_h\|^2\le N\sum_h\|u_h\|^2\le N E_0$ with the corresponding inner or outer mass bound. This gives the same coefficients with $\alpha_g=1$ and no node slack term. The same positive semidefinite bound applies to redundant shifts, with inner-layer coefficient
\begin{equation}\label{eq:redundant-bin-residual}
 C(1+\log n)\sqrt{a_j},\qquad a_j<2b_n .
\end{equation}
The sums of the two types of layer coefficients satisfy
\begin{equation}\label{eq:layer-series}
 \begin{aligned}
 \sum_{j\ge0}\xi_gJ_g\sqrt{a_j}&\le C\xi_gJ_g\to0,\\
 \sum_{a_j<2b_n}(1+\log n)\sqrt{a_j}
     &\le C_K(1+\log n)\sqrt{\sigma/\sqrt n}\to0 .
 \end{aligned}
\end{equation}

If $\|Z_{gj}\|^2\le k_{gj}(E_{gj}+\mathcal E_{\mathrm{slack},gj})$ for the contribution of each layer, the triangle and Cauchy--Schwarz inequalities give
\begin{equation}\label{eq:sum-residuals}
 \Big\|\sum_{g,j}Z_{gj}\Big\|^2\le
   \Big(\sum_{g,j}k_{gj}\Big)\Big(\sum_{g,j}(E_{gj}+\mathcal E_{\mathrm{slack},gj})\Big).
\end{equation}
A finite sample occupies finitely many layers, and \eqref{eq:layer-series} holds for every subset of layers. Since $h_i\in V$, its zero-frequency coefficient vanishes. Each remaining Fourier coefficient of $h_i$ has absolute value at most $C\norm{W_i}$. Split a complex coefficient into the positive and negative parts of its real and imaginary components and use \eqref{eq:facet-bin-residual}--\eqref{eq:sum-residuals} for each of the four nonnegative weight systems. Within the direct sum for a fixed $g$, project onto coordinate $k$ and multiply by $q_k^{-1/2}$ to recover $\widetilde V_i f_k$. All $q_k$ are fixed and positive, and there are finitely many shifts and frequencies. Sum these estimates and restore the rows discarded once per shift. On the union of these layers, denoted by $\mathrm{single}$, this gives
\begin{equation}\label{eq:single-residual}
 \Big\|\sum_{\mathrm{single}}\widetilde V_i h_i\Big\|^2
       \le o(1)(E+\mathcal E_{\mathrm{slack}}).
\end{equation}
Because \eqref{eq:layer-subsets} holds for every subset on the data event \eqref{eq:layer-count}, \eqref{eq:single-residual} holds simultaneously for all feasible $X$ and their choices of bins and weights.

For the central region, take the ball $B(x,\eta)$ of Lemma~\ref{lem:pop-direction} small enough that $\ell(v,W)$ is bounded below. Since $\ell(v,v)=1$ and it is uniformly Lipschitz as a function of $W$, $\norm{W-\ell(v,W)v}\le C(\norm{Y-x}+\norm{v-v_0})$ there. Its second moment contribution on $\Omega_K$ is $O_K(\sigma^2)$. Outside that ball, $\norm{W-\ell v}^2/\ell\le C\norm W/\sigma^2$ and the Gaussian tail moment contributes $o(1)$. On the balanced region bound the same integrand by $C\norm W/d_{(1)}$. Combining \eqref{eq:balanced-area} with the positive Gaussian cost of the full boundary gives
\begin{equation}\label{eq:balanced-moment}
 \sup_{v\in\Omega_K}\E_v\!
 \left[\frac{\norm{W-\ell(v,W)v}^2}{\ell(v,W)}
       \one_{\mathrm{balanced}}\right]\le
 C\sigma^{-r}e^{-c/\sigma^2}\delta_n\longrightarrow0.
\end{equation}
Apply \eqref{eq:block-transfer} row by row to each nonnegative integrand on the central and balanced regions. Averaging and applying Markov's inequality, first at fixed $K$ and then as $K\to\infty$, gives empirical averages $o_p(1)$ on both regions. By \eqref{eq:augmented-energy},
\[
 \Big\|\sum_{i\in B}\widetilde V_i h_i\Big\|^2
 \le\Big(\sum_i\ell_i\norm{\widetilde V_i}_{\rm op}^2\Big)
     \sum_{i\in B}\frac{\norm{h_i}^2}{\ell_i}=o_p(1) E .
\]

This holds for either region $B$. For the correction $e_i-h_i$, Cauchy--Schwarz and \eqref{eq:augmented-energy} give $\|\sum_i\widetilde V_i(e_i-h_i)\|^2\le (1-D_n/T)^2 T(2TE/D_n^2)=2(R-1)^2 E$. Combining the three regional bounds with \eqref{eq:single-residual} and $R\to_p1$ gives one error coefficient for all feasible matrices on the same data event.

\Needspace{7\baselineskip}
On the event where $v\in U$, $D_n>0$, and all $\ell_i>0$, take
\begin{equation}\label{eq:uniform-residual}
 \varepsilon_n=\sup_{\substack{X\in\mathcal F_{L,n}\\E+\mathcal E_{\mathrm{slack}}>0}}
       \frac{\norm{z-\bar U m}^2}{E+\mathcal E_{\mathrm{slack}}},
 \qquad \varepsilon_n\xrightarrow{\mathbb P}0 .
\end{equation}
Use zero for an empty supremum or outside the stated event. The numerator $\sum_{i,j}\ip{e_i}{X_{ij}e_j}$ and both energies are continuous in the blocks. On the relatively open set $E+\mathcal E_{\mathrm{slack}}>0$ the quotient is continuous, so restricting a fixed countable dense family to that set gives the same supremum and proves measurability. By \eqref{eq:augmented-energy} and weighted Cauchy--Schwarz, the numerator is at most $(2CTE/D_n^2)\sum_i\norm{e_i}^2/\ell_i$, making the supremum finite. The common estimates at fixed $K$ and Lemma~\ref{lem:direction-concentration} give \eqref{eq:uniform-residual} by taking $n\to\infty$ and then $K\to\infty$. For $E+\mathcal E_{\mathrm{slack}}=0$ the residual vanishes by Proposition~\ref{prop:matching-budget}.

Since $R\to_p1$, both $\varepsilon_n<2R-1$ and $\varepsilon_n\le2$ hold with probability tending to one. Proposition~\ref{prop:matching-budget} and \eqref{eq:uniform-energy-loss} give uniqueness of the full relative matrix, proving \eqref{eq:subcritical-tightness}.\hfill$\square$

\end{document}